\documentclass{article}
\usepackage[T1]{fontenc}
\usepackage{microtype,graphicx,booktabs,array,xurl}
\usepackage[hyperfootnotes=false]{hyperref}

\let\preprintContentsLine\addcontentsline
\usepackage[preprint]{icml2027}
\let\addcontentsline\preprintContentsLine
\usepackage{amsmath,amssymb,mathtools,amsthm}
\hypersetup{pdftitle={Replication Counts for Estimating a Distribution of Means},pdfsubject={Preprint},bookmarksnumbered=true}
\newtheorem{theorem}{Theorem}
\newtheorem{lemma}[theorem]{Lemma}
\newtheorem{proposition}[theorem]{Proposition}
\newcommand{\E}{\mathbb{E}}
\newcommand{\R}{\mathbb{R}}
\newcommand{\Prb}{\mathbb P}
\newcommand{\TV}{\mathrm{TV}}
\newcommand{\KL}{\mathrm{KL}}
\newcommand{\one}{\mathbf 1}
\newcommand{\norm}[1]{\left\lVert #1\right\rVert}

\newtheorem{corollary}[theorem]{Corollary}

\icmltitlerunning{Replication Counts for Estimating a Distribution of Means}
\begin{document}
\twocolumn[
  \icmltitle{Replication Counts for Estimating a Distribution of Means}
  \begin{icmlauthorlist}
    \icmlauthor{Yi Liu}{uni}
  \end{icmlauthorlist}
  \icmlaffiliation{uni}{Department of Mathematics and Statistics, \mbox{York University}, Toronto, Ontario, Canada}
  \icmlcorrespondingauthor{Yi Liu}{yliu42@yorku.ca}
  \icmlkeywords{Distribution estimation, Wasserstein distance, optimal allocation, repeated measurements}
  \vskip 0.3in
]
\printAffiliationsAndNotice{}
\begin{abstract}
We study how to divide a budget of \(B\) measurements among
independently sampled subjects to estimate the population
distribution of their means. With no separate limit on recruitment, the minimax expected
\(1\)-Wasserstein error is of order \((B\log B)^{-1/4}\) when
all subjects receive the same number of measurements.
Allowing replication counts to vary across subjects improves
the rate to \(B^{-1/3}\). A design fixed in advance attains
this rate, and fully adaptive sampling cannot improve its order.
Our estimator uses short records from many subjects.
In progressively smaller groups, it pairs each longer record
with its own prefix to estimate how the distribution of sample
means changes with further replication.
We allow unbounded measurements. Conditional on a subject's law,
repeated measurements are iid with mean in \([0,1]\) and variance
at most one.
We also determine the cost of limiting the number of subjects
or the number of distinct replication counts.
\end{abstract}

\section{Introduction}

One measurement per subject suffices to estimate a population
mean. Estimating the distribution of individual means requires
replication. For example, a single binary response per subject
has the same distribution whether every subject succeeds with
probability \(1/2\) or half the subjects always succeed and the
other half always fail.

A classical instance of this design problem arises in estimating
test norms. With a budget of \(7{,}000\) responses,
\citet{lordnorms} compared giving all \(70\) items to \(100\)
examinees with giving \(7\) items each to \(1{,}000\) examinees.
In the binomial model of \citet{lord}, an examinee's true score
on the proportion scale is the probability of a correct response.
Longer tests measure each true score more precisely. Shorter tests
sample more of the population whose score distribution determines
the percentile ranks.

The difficulty persists even with an arbitrarily large population
sample. With \(t\) conditionally independent Bernoulli trials per
subject, the population distribution of the number of successes
determines exactly the first \(t\) moments of the success probability.
Distributions with those same moments can differ by order \(1/t\)
in \(1\)-Wasserstein distance \(W_1\)~\citep{tian,vin}. On the line,
\(W_1\) is the integrated absolute error of the quantile function.
It thus measures how accurately the subject means are recovered
across the whole range of population percentiles.

In both test designs, every examinee receives the same number of
items. An alternative is to give additional items to only some
examinees. The recipients can be selected in advance or on the
basis of their initial responses.

We compare these designs under a budget of \(B\) measurements
with no separate limit on recruitment. Each subject has a
measurement distribution with mean in \([0,1]\) and variance at
most one. Subjects are sampled independently, and measurements
are independent conditional on the subject distributions.

With equal replication, the minimax expected \(W_1\) error is of
order \((B\log B)^{-1/4}\), even if the data determine the common
number of measurements. Unequal replication reduces the error to
order \(B^{-1/3}\). The replication counts can all be fixed in
advance. Even for Bernoulli measurements, no adaptive design
can improve this rate by using past outcomes to decide whom
to measure next.

The estimator in Section~\ref{sec:pair} uses many short records
to estimate the distribution of noisy sample means. To estimate
how this distribution changes with further replication, we
compare each longer record with its own initial segment.
The two sample means contribute differently to the empirical
distribution function only on the interval between them.
The expected width of this interval tends to zero with replication,
even for populations with atoms. Successive corrections can
therefore be estimated with progressively fewer subjects.

The minimum number of subjects needed to attain the \(B^{-1/3}\)
rate is of order \(B^{2/3}\). With a limit of \(n\) subjects,
Theorem~\ref{th:main} gives the more general minimax rate
\(n^{-1/2}\vee B^{-1/3}\).
The sampling error \(n^{-1/2}\) remains even if the individual
means are observed exactly.

Section~\ref{sec:counts} gives matching bounds under the same
moment conditions for each fixed limit on the number of distinct
replication counts. With unrestricted recruitment, the minimum
number needed for error at most \(A B^{-1/3}\) is asymptotic
to \(\log_2\log B\) for any sufficiently large fixed \(A\),
even under adaptive sampling.

\subsection{Related work}

For binomial mixtures, \citet{tian} and \citet{vin} study estimation
of the mixing law when each subject supplies a record of the same
length. For a common length fixed in advance, optimizing the bound of
\citet[Theorem~3.3]{vin} together with the sampling error gives
a lower bound of order \((B\log B)^{-1/4}\).
Section~\ref{sec:equal} gives a matching upper bound and
extends the lower bound to a common length chosen from the data.
For prescribed heterogeneous lengths, \citet{lbk} and
\citet{lk} consider smooth mixing densities. Here the mixing law
may have atoms and the lengths are design variables.

The allocation problem also arises in nested
simulation~\citep{leeglynn} and single-cell sequencing~\citep{kks}.
For the quadratic Wasserstein barycenter of random laws,
\citet[Theorem~1]{dewbar} studies a related budget constraint.
For Bernoulli laws that result implies an upper bound of order
\(B^{-1/4}\) for our loss. Section~\ref{sec:pair} explains how
controlling the bias directly in \(W_1\) yields a sharper bound.
A matching lower bound of order \(B^{-1/3}\) follows from
one marginal of the two-arm construction in
\citet[Appendix~D.2.1]{lin} for the regret of a decision to
take another trial.

Our paired corrections use multilevel Monte Carlo~\citep{giles,gnr}.
Earlier constructions couple records to estimate a smooth function
of a coin bias~\citep[Algorithm~3]{lv} or a probability at one
threshold~\citep{gha}. Integrating over thresholds controls the
entire distribution. Estimating a single functional can require
a different allocation~\citep{wang,lv}. Two binary responses
identify two moments, while even all odd majority-vote accuracies
may fail to identify the mixing law~\citep{liu-pair,liu-curve}.
\citet{ye} gives confidence regions for functionals on a fixed
benchmark.

For goodness-of-fit testing under a total budget, \citet[Theorem~1]{dewtest}
obtains a doubly logarithmic threshold for the number of batches
needed to attain the optimal cost up to logarithmic factors.
A single batch may assign many different lengths. Our upper
bounds use one batch, while our lower bounds allow unlimited
batches. To handle data-dependent choices of lengths, we combine
local moment matching~\citep{han} at several scales.

\section{Optimal estimation under a measurement budget}\label{sec:pair}

Subjects have iid random laws \(Q\) on \(\R\) with means
\(\theta\in K=[0,1]\) and \(\int (x-\theta)^2\,dQ(x)\le1\)
almost surely. The target is the law \(P\) of \(\theta\). Conditional
on the subject laws, each subject supplies an independent stream
of iid observations from its law. The distribution of \(Q\), including
its conditional law given \(\theta\), is unknown.

Before each observation the experimenter can recruit a new
subject or revisit an earlier one. On every run the numbers of subjects
and observations are bounded by positive integers \(n\) and \(B\),
respectively. Each observation counts once against \(B\), including the
first observation of each new subject. The decision at each step may depend on all earlier observations
and on a private random seed independent of the subject laws and measurements.
A preassigned design fixes the allocation before any observations.
Let \(R(n,B)\) be the infimum over designs and probability-valued
estimators \(\widehat P\) of the worst expected loss
\(\E W_1(\widehat P,P)\) over these laws, with ground distance
\(|x-y|\). The expectation includes the subject laws,
observations and any randomization.

\begin{theorem}\label{th:main}
There are absolute constants \(0<c\le C<\infty\) such that for all
positive integers \(n,B\),
\[
 c\big(n^{-1/2}\vee B^{-1/3}\big)
 \le R(n,B)\le C\big(n^{-1/2}\vee B^{-1/3}\big).
\]
The upper bound holds for a preassigned design. The lower bound
holds for adaptive sampling even when each subject's conditional
law is Bernoulli.
\end{theorem}

Even observing all \(n\) means exactly leaves sampling error of order
\(n^{-1/2}\). The second term reflects the cost of resolving nearby
means. In the Bernoulli construction of Section~\ref{sec:sequential},
each of \(M\) equally weighted atoms moves left or right by \(c/M\)
from its known center. A trial at that center contributes only
\(O(c^2/M^2)\) divergence for the corresponding sign flip. Even if
the center is revealed, the budget allows at most \(B/M\) trials per
center on average. At \(M=\lceil B^{1/3}\rceil\) and small fixed \(c\),
a constant fraction of the independent uniform signs remain uncertain,
giving expected \(W_1\) error of order at least \(B^{-1/3}\).
Appendix~\ref{app:multi} treats vector observations.

\subsection{Paired empirical distributions}

The construction first estimates a distribution of noisy means.
Successive corrections preserve total mass but may produce negative
weights. To measure the error before projection, we use the dual
Lipschitz norm
\(\norm{\nu}_{\rm Lip}=\sup_{\operatorname{Lip}(f)\le1}|\int f\,d\nu|\)
for a signed measure \(\nu\) of mass zero on \(K\). By Kantorovich
duality, \(W_1(P,P')=\norm{P-P'}_{\rm Lip}\).

For subject \(i\) with mean \(\theta^{(i)}\), let \(U_i(t)\) be the sample mean of its first
\(t\) observations, projected onto \(K\), and let \(P_t^*\) be its
unconditional law at a deterministic \(t\). This law depends on the
full population of observation laws, even when \(P\) is fixed.
Conditional independence and projection
give
\[
     \E |U_i(t)-\theta^{(i)}|^2\le 1/t,\qquad
     W_1(P_t^*,P)\le t^{-1/2}.
\]

Fix lengths \(t_b<\cdots<t_L\) and nested sets of subjects.
All \(N\) subjects supply the first \(t_b\) observations. At each
subsequent level \(j\), the first \(m_j\) subjects have their
records extended to \(t_j\), with \(N\ge m_{b+1}\ge\cdots\ge m_L\).
All counts and the ordering of the subjects are fixed in advance.
The exact observation cost is
\(Nt_b+\sum_{j=b+1}^L m_j(t_j-t_{j-1})\), since an extension reuses
the prefix. The signed estimate is
\begin{equation}\label{eq:paired}
 \widetilde P=
 \frac1N\sum_{i=1}^N\delta_{U_i(t_b)}
 +\sum_{j=b+1}^{L}\frac1{m_j}\sum_{i=1}^{m_j}
     \big(\delta_{U_i(t_j)}-\delta_{U_i(t_{j-1})}\big).
\end{equation}
Because the ordering is fixed in advance, the prefixes of subjects selected for extension have the same law as records at the preceding level. Each extended mean is paired with its own prefix mean. Each correction has mass
zero and expectation \(P_{t_j}^*-P_{t_{j-1}}^*\), so
\(\E\widetilde P=P_{t_L}^*\). The bias of this signed estimate therefore comes entirely
from the measurement error at the last length.

In one dimension \(\norm{\nu}_{\rm Lip}=\int_0^1|\nu([0,x])|\,dx\)
for every signed measure of mass zero. This follows by integration
by parts, choosing the derivative of the test function to match the
sign of the cumulative function. For a pair \(U,V\in[0,1]\), write
\(D(x)=\one_{\{U\le x\}}-\one_{\{V\le x\}}\). Since \(D^2\) is the
indicator of the interval between \(U\) and \(V\),
\[
                   \int_0^1 D(x)^2\,dx=|U-V|.
\]
Let \(Z\) be the empirical average of \(\delta_U-\delta_V\)
over \(m\) independent copies of \((U,V)\), less its expectation. Cauchy--Schwarz
and independence give
\begin{equation}\label{eq:scalar}
 \E\norm Z_{\rm Lip}
 \le \left(\int_0^1 \frac{\operatorname{Var}\!(D(x))}{m}\,dx\right)^{1/2}
 \le \sqrt{\E|U-V|/m}.
\end{equation}
In \eqref{eq:paired}, \(U=U_i(t_j)\) and \(V=U_i(t_{j-1})\)
estimate the same \(\theta^{(i)}\), so \(\E|U-V|\le 2/\sqrt{t_{j-1}}\).
The base empirical distribution has expected fluctuation at most
\(1/(2\sqrt N)\) by the same variance argument for one indicator.
The triangle inequality therefore gives
\begin{equation}\label{eq:fluct}
 \E\norm{\widetilde P-P_{t_L}^*}_{\rm Lip}
 \le \frac1{2\sqrt N}
      +\sum_{j=b+1}^L \frac{\sqrt 2}{t_{j-1}^{1/4}\sqrt{m_j}} .
\end{equation}
Reusing subjects induces dependence across levels, but the bound uses
independence only within each level. Section~\ref{sec:experiment}
compares these paired corrections with corrections using disjoint groups
at the same cost.

The correction in \eqref{eq:paired} can leave negative masses.
To obtain a probability estimate, distribute each signed mass
linearly between adjacent grid points on \([0,1]\) at mesh at most
\(\eta\), including both endpoints. This map contracts the dual
norm since linear interpolation preserves the unit Lipschitz bound.
On the grid choose a probability vector \(\widehat P\) minimizing
the dual distance to the rounded estimate. This is a finite linear
program by duality, with ties resolved lexicographically. The rounded
\(P_{t_L}^*\) is feasible. Thus the projection at most doubles the
fluctuation, and
\begin{equation}\label{eq:project}
 \E W_1(\widehat P,P)
 \le 2\E\norm{\widetilde P-P_{t_L}^*}_{\rm Lip}+\eta+t_L^{-1/2}.
\end{equation}

For comparison, when the subjects are Bernoulli, the quantile of
a subject with mean \(p\) at level \(u\) is
\(\one_{\{p>1-u\}}\). For mixing distribution function \(F\), the
quadratic Wasserstein barycenter therefore has quantile \(1-F(1-u)\)
almost everywhere. Its \(W_2\) loss is the \(L^2\) distance between
mixing distribution functions, which dominates our \(L^1\) loss.
The general bound of \citet[Theorem~1]{dewbar} then gives
\(O(B^{-1/4})\). The squared quantile error in that paper's
Lemma~2 is \(O(t^{-1/2})\) in expectation. Taking the square root yields a bias bound
of order \(t^{-1/4}\) for the barycenter in \(W_2\).
For the distribution of means, the direct coupling above bounds
the bias in \(W_1\) by \(t^{-1/2}\).

\subsection{Allocation from the longest records}\label{sec:allocation}

Take \(t_j=4^j\). A correction costs at most \(m_j4^j\) observations
and its contribution to \eqref{eq:fluct} is \(2^{1-j/2}/\sqrt{m_j}\).
Working back one level divides the length by four. Multiplying the
number of subjects by \(c\) at the same time multiplies these two
bounds by \(c/4\) and \(\sqrt{2/c}\), respectively. Both are less
than one for \(2<c<4\). For any such ratio the budget fraction assigned to the
finest correction can be chosen small enough to sum the costs.
We use \(c=2\sqrt2\) and the fraction \(1/16\).

A final length of order \(B^{2/3}\) bounds the measurement bias by
\(O(B^{-1/3})\). For sufficiently large \(B\), set
\[
\begin{gathered}
J=\left\lceil\frac{\log_2 B}{3}\right\rceil,\qquad
  N=n\wedge\lfloor B/8\rfloor,\\
b=\max\{j\ge0:N4^j\le B/4\},\qquad L=b\vee J .
\end{gathered}
\]
The maximum defining \(b\) is over integers.
For \(b\ge J\) all records end at the base length \(4^b\).
Otherwise, for \(0\le k<J-b\), use
\begin{equation}\label{eq:backward}
 m_{J-k}=\left\lfloor\frac{B}{16\cdot4^J}(2\sqrt2)^k\right\rfloor .
\end{equation}
When \(n\asymp B^{2/3}\), each subject supplies order \(B^{1/3}\)
observations on average. Only order \(B^{1/3}\) subjects supply the
longest records, of length \(4^J\asymp B^{2/3}\). Their prefixes
also contribute to every coarser level.

When \(b<J\), maximality of \(b\) gives \(N4^{b+1}>B/4\).
Since \(2\sqrt2<4\), the largest correction group therefore satisfies
\[
 m_{b+1}\le B/(16\cdot4^{b+1})<N/4.
\]
When corrections are needed, the smallest unrounded size is \(B/(16\cdot4^J)\ge B^{1/3}/64\).
Once this is at least two, rounding down loses at most a factor of two.
Even charging the full length at each level gives total cost at most
\[
              N4^b+\sum_{j=b+1}^L m_j4^j
              \le B/4+\frac{B}{16}\sum_{k\ge0}2^{-k/2}<B .
\]
For \(B<16\) or \(B/(16\cdot4^J)<2\) we may return \(\delta_0\)
without sampling. These bounded budgets only change the risk constant.

\begin{proof}[Proof of the upper bound in Theorem~\ref{th:main}]
With \(\eta=2^{-L}\), the last two terms of \eqref{eq:project}
sum to at most \(2^{1-J}\). By \eqref{eq:backward}, the correction
sum in \eqref{eq:fluct} is bounded by
\[
 C\frac{2^{J/2}}{\sqrt B}\sum_{k\ge0}2^{-k/4}
       \le C' B^{-1/3}.
\]
The base error is \(O(N^{-1/2})=O(n^{-1/2}+B^{-1/2})\).
\end{proof}

\subsection{Lower bounds for sequential designs}\label{sec:sequential}

\begin{proof}[Proof of the lower bound in Theorem~\ref{th:main}]
We restrict the observations to conditionally independent Bernoulli
trials. From \(n\) iid draws of the latent mean, one can simulate
any admissible experiment by assigning the draws in order of recruitment
and generating replicates as requested. Thus a lower bound for directly
observed iid samples applies to all such designs.

For a prior on \(P\), draw \(2n\) independent points \(Z_i\) from a
law \(H\) on \(K\), then take \(P=(2n)^{-1}\sum_i\delta_{Z_i}\).
Reveal the indices of the \(n\) draws as well as their values.
The \(k\) unobserved points remain iid from \(H\), with \(n\le k\le2n\).
By the triangle inequality the posterior expected loss is at least
half the expected distance between two independent posterior draws.
Their common observed atoms cancel in the dual norm. The conditional
lower bound is therefore
\begin{equation}\label{eq:posterior}
        \frac{k}{4n}\E W_1(H_k,H'_k),
\end{equation}
where \(H_k,H'_k\) are independent empirical measures of size \(k\)
from \(H\). For \(H\) uniform on \(\{0,1\}\), the difference
between the counts of ones has variance \(k/2\) and fourth moment
\(O(k^2)\). Its expected absolute value is at least \(c\sqrt k\)
by interpolation. Dividing by \(k\) gives a lower bound of order
\(n^{-1/2}\) in \eqref{eq:posterior}.

The measurement lower bound follows from the sign experiment
of \citet[Appendix~D.2.1]{lin}. In their notation set the training
budget to \(B\) and their fresh-task trial count to
\(s=\lceil B^{2/3}\rceil\). Their second arm has a marginal law
with \(J=1+\lfloor\sqrt{s}/12\rfloor\) equally weighted atoms at
\(u_i+\omega_i\Delta\), where the \(u_i\) are \(4/\sqrt{s}\)
apart and \(\Delta=1/(32\sqrt{s+B/J})\). Using just this arm
and dropping the fresh task can only reduce the information about
the signs. Their average probability of sign error remains bounded
below. Since the atoms retain their order, flipping \(v\) signs
changes the law by \(2v\Delta/J\) in \(W_1\). A nearest-family
decoder gives a risk lower bound of order \(\Delta\asymp B^{-1/3}\).

We give the calculation with simpler constants, also for use in the
vector experiment. Take \(M=\lceil B^{1/3}\rceil\)
centers \(x_i\) in \([1/4,3/4]\) spaced \(1/(2M)\) apart.
For \(\omega\in\{-1,1\}^M\) let \(P_\omega\) be uniform on
\[
                   x_i+\omega_i a,\qquad a=c/M,\qquad 1\le i\le M,
\]
where \(0<c\le 1/8\) is an absolute constant to be fixed below.
Any two different points in the union of the
supports are at least \(2a\) apart. Hence a Hamming distance of \(u\)
implies Wasserstein distance at least \(2au/M\).

Reveal the center index of each new subject. For each experiment
let \(T_i\) count measurements of subjects with center \(i\), and write
\(L_\omega\) for the law of the entire transcript, including the
algorithm's coins. For a flip of bit \(i\), denoted by \(\omega^{(i)}\),
the entropy chain rule gives
\begin{equation}\label{eq:flip}
   \KL(L_\omega\Vert L_{\omega^{(i)}})
      \le C a^2 \E_\omega T_i .
\end{equation}
The conditional law of the next action is the same given the history,
as is the center law at recruitment. Only observations from center
\(i\) change, and their conditional divergence is bounded by the
Bernoulli chi-squared divergence since the means lie in
\([1/8,7/8]\). We pad the transcript with null actions after stopping.
Since \(\sum_i T_i\le B\), averaging over uniform \(\omega,i\) gives
an upper bound of
\(Ca^2 B/M\le Cc^2\). By Pinsker's inequality and concavity, the
average total variation is at most \(1/2\) for small enough \(c\).
Pairing neighboring signs gives expected Hamming error at least
\(M/4\) for any decoder, averaged over the uniform signs. Mapping an arbitrary estimate
to a nearest \(P_\omega\) at most doubles its loss, so the expected
risk is at least \(a/4\) under uniform signs. This proves the other
term of the bound.
\end{proof}

\section{The cost of equal replication}\label{sec:equal}

Suppose that every recruited subject must have the same final
number of measurements. With no separate limit on recruitment,
the minimax error is of order \((B\log B)^{-1/4}\) for \(B\ge2\).
To see what the design constraint costs, we allow the estimator
to use the full records. The empirical distribution of sample
means need not attain the best rate under this constraint.

\subsection{A common length fixed in advance}\label{sec:one}

With \(m\ge2\) independent subjects and \(t\ge1\) measurements
per subject, the minimax expected \(W_1\) error has order
\begin{equation}\label{eq:fixed}
        m^{-1/2}\vee t^{-1}\vee(t\log m)^{-1/2}.
\end{equation}
The terms reflect population sampling, the finite number of
identifiable moments in the binary model, and the difficulty
of estimating high moments from noisy records.

For the lower bound, direct sampling costs order \(m^{-1/2}\).
When \(t\le m\), \citet[Theorem~3.3]{vin} gives the term
\((t\log m)^{-1/2}\) in the Bernoulli model. It also follows from
Lemma~\ref{le:threshold} with budget \(mt\) and \(N=0\), since no
record exceeds \(t\) and \(\log(mt)\le 2\log m\). For \(t>m\),
the direct-sampling bound suffices up to a constant. Finally,
condition \(Z/(t+1)\), with \(Z\sim\mathrm{Bin}(t+1,1/2)\),
on even or odd parity of \(Z\). The mixing laws agree through moment \(t\)
by the finite difference identity, hence have identical count
laws, but their supports are separated by at least \(1/(t+1)\).
The three terms also follow from \citet[Theorem~3]{kania}:
testing whether the estimate is farther than half the separation
from the reference law bounds both errors by twice the maximum
expected estimation loss divided by the separation.

To attain \eqref{eq:fixed} under the moment assumptions of
Section~\ref{sec:pair}, we extend binomial count statistics to
real measurements. For observations \(X_1,\ldots,X_t\) on a subject with mean \(\theta\),
put \(Y_i=(X_i+1)/3\) and \(p=(\theta+1)/3\). Given the subject law,
\(Y_i\) has mean \(p\) and
\[
 \mathrm{Var}(Y_i\mid Q)\le 1/9 \le p(1-p),
 \qquad 1/3\le p\le 2/3 .
\]
We compare this record with independent Bernoulli observations
of mean \(p\). For a statistic taking value \(b_k\) on \(k\) successes,
form the polynomial
\[
 H(y)=\sum_{k=0}^t b_k [z^k]\prod_{i=1}^t(1-y_i+y_i z),
\]
where \([z^k]\) extracts a coefficient. On binary inputs \(H\)
is the original statistic. For real inputs the coefficients may
be signed. Multiplying the linear factors successively computes
them without enumerating subsets.

The key property of \(H\) is that it is affine in each observation
separately. Holding all other coordinates fixed, write
\(H=A+D Y_i\). Replacing \(Y_i\) by an independent Bernoulli
variable of mean \(p\) leaves the conditional expectation unchanged
and increases the conditional second moment by
\(D^2\{p(1-p)-\mathrm{Var}(Y_i\mid Q)\}\ge0\).
Thus for \(L\mid Q\sim\mathrm{Bin}(t,p)\), repeated replacement gives
\[
 \E[H(Y)\mid Q]=\E[b_L\mid Q],\quad
 \E[H(Y)^2\mid Q]\le \E[b_L^2\mid Q].
\]
This comparison uses no higher moments of the observations.

Write \(G\) for the law of \(p\). We estimate \(G\) and then
push the estimate forward by \(u\mapsto\min\{1,\max\{0,3u-1\}\}\).
This map recovers \(\theta\) from \(p\) and multiplies the
\(W_1\) error by at most three. In the Bernoulli model alone,
one can work directly with the observed counts and \(p=\theta\).

Let \(T_j(\cos v)=\cos(jv)\). For any law \(P\) on \([0,1]\)
write \(\mu_j(P)=\int T_j(2x-1)\,dP(x)\) and collect the
first \(J\) such moments in \(\mu(P)\). For \(J\ge1\) equip
these vectors with the norm
\(\|v\|_*^2=\sum_{j=1}^J v_j^2/j^2\).
By \citet[Theorem~1]{musco}, rescaled to \([0,1]\),
\[
 W_1(P,P')\le C\big(J^{-1}+\|\mu(P)-\mu(P')\|_*\big).
\]

For \(1\le j\le t/2\), expand
\[
 T_j(2x-1)=\sum_{l=0}^t b_{jl}\binom tl x^l(1-x)^{t-l}.
\]
The Bernstein coefficients satisfy
\(\max_l|b_{jl}|\le4\exp(2j^2/t)\) by
\citet[Lemma~A.1]{zwc}, with Bernstein degree \(t\) and
Chebyshev degree \(j\). Their convention
\(T_j(1-2x)=(-1)^jT_j(2x-1)\) leaves the magnitudes unchanged.

Take \(J=\lfloor\min\{t,\sqrt{t\log m}\}/4\rfloor\).
If \(J=0\) then \(t\) is bounded and the unit risk bound suffices.
For each \(j\le J\), apply the extension above with \(b_k=b_{jk}\)
and average over the \(m\) subjects. The resulting estimate
\(\widehat\mu_j\) is unbiased for \(\mu_j(G)\), with
\[
 \begin{aligned}
 \E\|\widehat\mu-\mu(G)\|_*^2
 &\le \frac{C}{m}\sum_{j=1}^J j^{-2} e^{4j^2/t}\\
 &\le \frac{C'}m\left(1+\frac{m^{1/4}}{\sqrt t}\right).
\end{aligned}
\]
For \(j\le\sqrt t\) the exponential is bounded. At larger indices
it is at most \(m^{1/4}\), and the weights sum to \(O(t^{-1/2})\).
For \(t>m\) the final bound is \(O(1/m)\). For \(t\le m\),
\(m^{-3/4}t^{-1/2}\le C/(t\log m)\) since \(m^{-1/4}\log m\)
is bounded. Thus the variance bound is \(O(m^{-1}+J^{-2})\).

Fit a probability law to \(\widehat\mu\) in this norm.
From a fixed enumeration of finitely supported laws with
rational masses and rational support in \([0,1]\), choose the
first with moment vector within \(1/J\) of the infimum distance
to \(\widehat\mu\). This is measurable. By weak density and
continuity of the moments, the infimum is at most
\(\|\widehat\mu-\mu(G)\|_*\). The fitted vector is thus within
\(2\|\widehat\mu-\mu(G)\|_*+1/J\) of \(\mu(G)\).
The moment comparison, Jensen's inequality and the inverse
transformation give risk \(O(J^{-1}+m^{-1/2})\).

For \(mt\le B\) and \(m\ge2\), the geometric mean of the
first and last terms in \eqref{eq:fixed} is
\((mt\log m)^{-1/4}\ge(B\log B)^{-1/4}\).
Taking \(t\asymp\sqrt{B/\log B}\) and \(m=\lfloor B/t\rfloor\)
attains this order. The balancing choice \(t\asymp m/\log m\)
lies outside the regime of \citet[Theorem~20]{musco}.
For \(m=1\) the risk is of constant order.

\subsection{A common length chosen from the data}\label{sec:selected}

Conditioning on the final length can change the joint law of the
records, so the fixed-design lower bound cannot simply be averaged
over that length. We construct four populations that are difficult
to distinguish whether the design ends with short or long records.

For large \(B\), set
\[
 t=\lfloor\sqrt{B/\log B}\rfloor,\qquad
 m=\lfloor B/(t+1)\rfloor .
\]
Let \(E\) be the event that no subject receives more than \(t\)
measurements. On \(E^c\) every recruited subject receives at
least \(t+1\) measurements, so there are at most \(m\) subjects.
This uses the requirement of a common final length, including
for subjects recruited in a pilot stage.

For independent uniform signs \(u,v\), take the Bernoulli
mixing law \(G_{uv}=(P_u+Q_v)/2\). The component \(P_u\)
hides the first sign from short records. Specifically, take
\(P_+,P_-\) to be the first pair in the proof of
Lemma~\ref{le:threshold}. Their length-\(t\) prefix laws have
total variation at most \(B^{-3}/16\), while the Lipschitz
test there gives \(W_1(P_+,P_-)\ge c(t\log B)^{-1/2}\).
To hide the second sign from a small sample of subjects, let
\(Q_\pm\) put mass \(1/2\pm\delta\), \(\delta=1/(16\sqrt m)\), at one and the
remaining mass at zero. By the integral formula for \(W_1\),
flipping either sign changes \(G_{uv}\) by half the distance
between the corresponding component laws. Each resulting separation is at least
\(c(B\log B)^{-1/4}\).

To compare opposite \(u\) at fixed \(v\), stop just before any
record would exceed length \(t\). The stopped experiment preserves all paths
in \(E\) and can be simulated from the random seed and \(B\)
independent length-\(t\) prefixes. The two transcript laws thus
have total variation at most \(B^{-2}/16\).

For opposite values of \(v\) at fixed \(u\), stop instead just before
recruiting subject \(m+1\). This preserves all paths in \(E^c\).
We can simulate this experiment from \(m\) independent latent
means with their mixture labels. Only draws from \(Q_v\)
contribute to the divergence. The total divergence is at most
\(m\delta\log((1+2\delta)/(1-2\delta))\le8m\delta^2\).
Pinsker's inequality bounds total variation by \(1/8\).

Under the uniform prior, one of \(E,E^c\) has probability at
least \(1/2\). For that event some pair in the corresponding
comparison has average event probability at least \(1/2\).
Exclude aborted paths from the event in the stopped experiment.
The common part of the two transcript laws assigns the event
mass at least \(1/2-1/8\). There the two losses sum to at least
the separation by the triangle inequality. This proves the
lower bound for data-dependent common lengths. Bounded \(B\ge2\)
is covered by Theorem~\ref{th:main}.

\begin{figure*}[t]
\centering
\includegraphics[width=\textwidth]{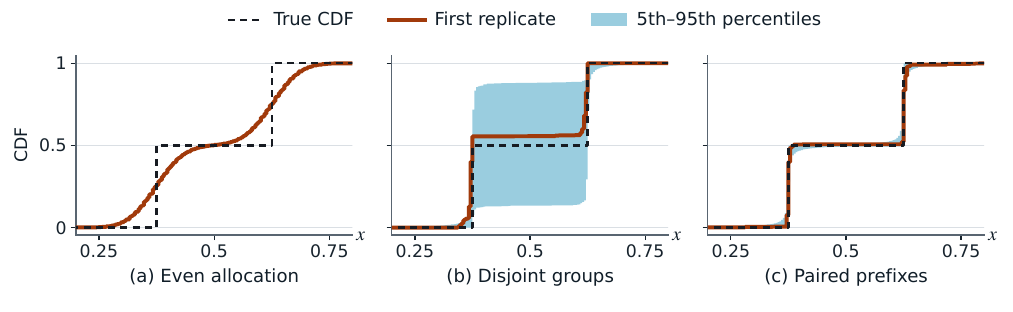}
\caption{Recovery of a two-point distribution. Panels (b) and (c) use the same observations.
Pairing stabilizes the height of the plateau. The solid curve shows the first replicate. Shading
gives the pointwise 5th to 95th percentiles over \(2{,}048\) repetitions.}

\label{fig:cdf}
\end{figure*}

\section{The number of distinct replication counts}\label{sec:counts}

We retain the measurement model of Section~\ref{sec:pair}.
The \emph{record length} of a subject is its final number of
measurements. Since every recruited subject costs at least one observation,
\(n=B\) represents the case with no separate recruitment limit.
Throughout this section let \(B\ge2\). At \(B=1\) the risk is
of constant order by Theorem~\ref{th:main}.

The geometric design of Section~\ref{sec:allocation} uses \(O(\log B)\)
different final counts. Larger jumps between successive lengths save
counts, but \eqref{eq:fluct} then charges the fluctuation of a costly
correction at the precision of a shorter prefix.

We consider two ways of limiting the number of lengths to \(r\).
In the first, the design specifies at most \(r\) positive integers
up to \(B\) before seeing any data. Only the independent seed
can enter this choice. The design may then use the observations to decide whom to recruit or revisit.
Every sampled subject must finish at one of the specified lengths.
Denote the minimax risk by \(R^{[r]}(n,B)\).
In the second, the design need only use at most \(r\) distinct final
lengths on each run. The lengths themselves can depend on the data.
Denote this risk by \(R_{\rm ad}^{[r]}(n,B)\).

Both classes allow the estimator to use the entire history.
A subject measured \(4t\) times contributes only the length \(4t\),
even if the estimator also uses its first \(t\) measurements.
A pilot subject dropped after \(t\) measurements contributes the
length \(t\), even if none of its data enter the estimate.
In particular, at \(r=1\) the second class allows the data to
determine both the common length and the number of subjects.

\begin{theorem}\label{th:depth}
For integers \(r\ge1\) and \(B\ge2\), put
\[
       a_r=\frac{1-2^{-r}}{3-2^{1-r}}.
\]
There are absolute constants \(c,C>0\) for which
\[
\begin{gathered}
\frac{c (B\log B)^{-a_r}}{(r+1)^3}
       \ \le\ R_{\rm ad}^{[r]}(B,B)\\
\le\ R^{[r]}(B,B)\ \le\ C B^{-a_r}.
\end{gathered}
\]
The upper bound is attained by a preassigned design. The lower
bound holds even for Bernoulli measurements.
\end{theorem}

For fixed \(r\), we can recover the logarithmic factor and
allow an arbitrary recruitment cap. The same rates hold for
the binary submodel and the full class of measurement laws.

\begin{proposition}[Fixed number of final lengths]\label{prop:common}
For each fixed integer \(r\ge1\), uniformly over \(n\ge1\) and \(B\ge2\),
\[
\begin{aligned}
 R_{\rm ad}^{[r]}(n,B)&\asymp_r R^{[r]}(n,B)\\
 &\asymp_r n^{-1/2}\vee (B\log B)^{-a_r}.
\end{aligned}
\]
A fully preassigned design attains the upper bound. The lower
bound holds even for Bernoulli measurements.
\end{proposition}

At \(r=1\) this recovers the equal-replication rate in
Section~\ref{sec:equal}. For \(r=2,3\) the exponents are
\(3/10\) and \(7/22\). To obtain the fixed-\(r\) upper bound,
we estimate a different band of Chebyshev moments at each
length. Higher moments require longer records, but receive
smaller weights in the moment comparison of
Section~\ref{sec:one}. Appendix~\ref{app:common} gives the
cutoffs and shows how to meet the recruitment cap.

The deficit of \(a_r\) from \(1/3\) decays geometrically in \(r\).
To turn this observation into a sharp first-order result on the
number of lengths, we use both the uniform upper constant and the
explicit dependence on \(r\) in the lower bound of Theorem~\ref{th:depth}.

\begin{corollary}\label{co:depth}
With \(n=B\), there is a constant \(C_0\) such that for any fixed \(A\ge C_0\)
the least \(r\) satisfying \(R^{[r]}(B,B)\le A B^{-1/3}\) obeys
\[
             r=(1+o(1))\log_2\log B .
\]
The same conclusion holds with \(R_{\rm ad}^{[r]}\) in place
of \(R^{[r]}\), and also if the allocation is entirely preassigned.
\end{corollary}

Indeed, the exponent deficit is of order \(2^{-r}\). Holding the
ratio \(B^{1/3-a_r}\) bounded requires \(2^{-r}\log B=O(1)\).
The logarithmic factors in the lower bound do not change the
leading term in \(r\) (Appendix~\ref{app:uniform}).

\begin{figure*}[t]
\centering
\includegraphics[width=\textwidth]{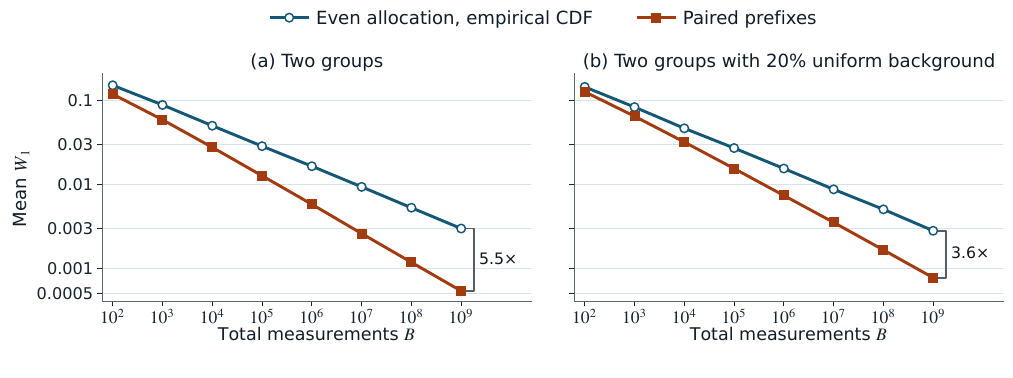}
\caption{Mean \(W_1\) distance over \(8{,}192\) repetitions at each budget. Each design uses exactly \(B\) measurements.
The brackets compare the empirical CDF with \(\lfloor\sqrt B\rfloor\) subjects to the paired estimator at \(B=10^9\) (even over paired).}

\label{fig:budget}
\end{figure*}

For the upper bound, take fresh groups of subjects at successive
lengths \(h_j^{-2}\), with \(h_0=1\) and rounding suppressed.
The cost for \(m_j\) subjects is \(m_j/h_j^2\). Even for a
large jump in length, pairing each record with its own prefix
bounds the fluctuation by \(\sqrt{2h_{j-1}/m_j}\) by
\eqref{eq:scalar}. Halving both quantities at each step back
from the last level controls their sums uniformly in \(r\).
The cost times the squared fluctuation bound,
\(2h_{j-1}/h_j^2\), must then decrease eightfold at each
step back. Appendix~\ref{app:uniform} solves this recursion
and Appendix~\ref{app:examples} gives two examples.

A related exponent appears in the testing problem of
\citet[Eq.~(2)]{dewtest}. Their bound on concentration after
\(j\) batches uses \(d_j=2+1/(2^j-1)\). Our exponent satisfies
\(1/a_r=1+d_r\), although the restriction here is on final
record lengths and allows any number of batches.

In Section~\ref{sec:selected} either short or long records are absent.
If no record ends in \((s,t]\), each subject who crosses \(s\)
requires at least \(t+1\) trials. Thus at most
\(N=\lfloor B/(t+1)\rfloor\) subjects cross \(s\).
For designs obeying this cap on every run, Lemma~\ref{le:threshold}
gives a Bayes risk lower bound of \(c\min\{h,\sqrt{h/N}\}\),
where \(h=(1\vee(s\log B))^{-1/2}\). At \(N=0\) the bound is
\(ch\). For \(s>0\), localized oscillations make even \(B\)
length-\(s\) prefixes nearly indistinguishable under alternative
mixing laws. At \(s=0\) the cap simply limits recruitment.

For large \(B\) and \(r\le\lceil\log_2\log B\rceil\), we choose
\(r+1\) disjoint ranges to balance these bounds. At least one
range is empty on each run, but which one may depend on the data.
With separate priors, each range might rarely be empty under its
own prior. Appendix~\ref{sec:lower} embeds all comparisons in a
single prior. For each range we stop just before exceeding its cap.
This preserves every run on which the range is empty and bounds
its contribution to expected loss without conditioning on that event.
For larger \(r\) or bounded \(B\), the
measurement lower bound of Theorem~\ref{th:main} suffices.

\section{Numerical experiments}\label{sec:experiment}

The design of Section~\ref{sec:allocation} uses many short
records to estimate the population frequencies and a few long
records to correct for measurement noise. We first isolate the
effect of pairing on a fixed set of Bernoulli observations.
We then compare the measurement costs of recovering the
distribution under even and unequal allocation.

\subsection{What the long records recover}

Suppose that the individual success probability is equally
likely to be \(3/8\) or \(5/8\). The population CDF has two
jumps of height \(1/2\). With \(65{,}536\) subjects and about
\(6.4\) million measurements, even allocation gives each
subject 97 or 98 trials. The empirical CDF of the resulting
sample means smooths both jumps (Figure~\ref{fig:cdf}a).

Only 16 subjects supply the longest records. On the
same data, we form the corrections in \eqref{eq:paired}
using either short records from other subjects or prefixes
of the long records. Both corrections have the same
expectation. As measurement noise vanishes, two means
from different subjects fall on opposite sides of \(1/2\)
with probability tending to \(1/2\).

Both estimates locate the jumps (Figure~\ref{fig:cdf}b,c).
At \(x=1/2\), the central \(90\%\) of CDF estimates range
from \(0.13\) to \(0.88\) with disjoint groups and from
\(0.49\) to \(0.51\) with pairing. Mean \(W_1\) error falls
tenfold, from \(0.047\) to \(0.0047\). With the same
measurements, using only the 16 longest records gives
mean error \(0.0255\) (Table~\ref{tab:prefix-comparison}).

\subsection{How the advantage changes with the budget}

When short records distinguish groups, recruiting more
subjects helps estimate their proportions. We consider
equal masses at \(0.05\) and \(0.95\), then replace \(20\%\)
of this population by a uniform component on \([0,1]\).
We selected these examples in a pilot study for gains at
small budgets and used independent simulations for
Figure~\ref{fig:budget} (Appendix~\ref{app:pilot}).

The even design divides \(B\) measurements among
\(\lfloor\sqrt B\rfloor\) subjects to balance sampling and measurement
errors in the empirical CDF. We rescale the design of
Section~\ref{sec:allocation} to spend the same budget
(Appendix~\ref{app:decimal}). At \(B=100\), 37 subjects
supply one observation, nine continue to four and
three of those nine continue to 16.

At this budget pairing reduces mean \(W_1\) error by
\(22\%\) and \(12\%\) relative to the even empirical CDF.

The advantage grows with the budget. Over all eight
budgets the fitted decay exponents are \(0.34\) and
\(0.32\) for pairing and \(0.24\) for the even empirical
CDF on both populations.

We also vary the number of subjects in the even
design. Among seven choices, 80 subjects give the
smallest error at \(B=100\), below that of pairing.
Pairing leads from \(10^3\) onwards. On both populations
its error at \(10^8\) is smaller than the minimum over
the seven even empirical CDFs at \(10^9\)
(Table~\ref{tab:cost}).

\begin{table}[!ht]
\centering
\caption{Mean \(W_1\) distance in units of \(10^{-3}\). The even row reports the minimum over seven sample sizes for each population. The mixture has a \(20\%\) uniform component.}
\label{tab:cost}
\begin{tabular*}{\columnwidth}{@{\extracolsep{\fill}}lccc@{}}
\toprule
Design & Budget & Two groups & Mixture\\
\midrule
Even & \(10^9\) & \(2.82\) & \(2.53\)\\
Paired & \(10^8\) & \(1.18\) & \(1.65\)\\
Paired & \(10^9\) & \(\mathbf{0.536}\) & \(\mathbf{0.771}\)\\
\bottomrule
\end{tabular*}
\end{table}

For the two equally weighted atoms, one trial gives a
classification error of \(0.05\). For the closer atoms in
Figure~\ref{fig:cdf} the error is \(3/8\), and even allocation
leads at small budgets (Figure~\ref{fig:original}).

\section{Conclusion}

When recruitment is unrestricted, varying the number
of measurements per subject improves the minimax
\(W_1\) rate from \((B\log B)^{-1/4}\) to \(B^{-1/3}\).
Pairing long records with their prefixes lets us estimate
successive corrections with fewer subjects. A design
fixed in advance attains this rate. Even for Bernoulli
observations, adaptive sampling cannot improve it.

\renewcommand{\bibsection}{\section*{\refname}\addcontentsline{toc}{section}{\refname}}
\setlength{\bibhang}{10pt}
\pagebreak[4]

\newpage
\appendix
\onecolumn
\section{Lower bounds for data-dependent counts}\label{sec:lower}

On each run, at least one of \(r+1\) disjoint ranges of replication
counts must be empty. The empty range can depend on the observations,
so conditioning on its absence can change the distribution of the
observed prefixes. With a separate prior for each threshold, the corresponding range might rarely be empty under its own prior. We therefore place the experiments for all the thresholds
in a single population and bound the loss on each absence event
under this common prior.

\subsection{Information above a replication threshold}

A subject crosses a threshold \(t\) upon receiving trial \(t+1\).
We construct a prior depending only on \(B,t\) and bound the risk
in terms of the number of subjects allowed to cross. The same prior
works for every cap and every adaptive design obeying it.
The use of an auxiliary label revealed only for long records
is related to \citet[Sections~3.1--3.2]{dewtest}. In that testing
problem short prefixes are replaced by a common reference law.
Here we compare two nearby mixing laws, retaining the actual
prefix in the conditional odds of the label. We will also need
the comparison on a data-dependent event.

\begin{lemma}\label{le:threshold}
For \(B\ge2\), let \(0\le t\le B\) be an integer and put
\(h=(1\vee(t\log B))^{-1/2}\).
There exists a prior on scalar Bernoulli mixing laws for which every
adaptive design with at most \(N\) subjects receiving more than \(t\)
trials has Bayes risk at least
\[
              c h\min\{1,(Nh)^{-1/2}\}.
\]
At \(N=0\) the minimum is interpreted as one.
\end{lemma}

\begin{proof}
Let \(M=\lceil 1/h\rceil\). We need \(M\) pairs of distributions
\(P_i^+,P_i^-\) on success probabilities. Their first \(t\) trials
should reveal very little about the choice within a pair, while
a Lipschitz function should still detect each choice locally.
For \(t=0\) take point masses at \(1/3\) and \(2/3\). For \(t>0\)
we construct the pairs on the circle, writing
\(x(\theta)=(1+\cos\theta)/2\) for the success probability.

Put \(K=12M\) and \(u_i=2\pi(2M+i-1)/K\) for \(1\le i\le M\).
These points lie in \([\pi/3,\pi/2]\), and the \(2M\) points
\(\pm u_i\) are distinct on the circular grid of size \(K\).
Use the Fej\'er kernel
\[
 F_K(v)=\frac1K\left|\sum_{l=0}^{K-1}e^{\mathrm i lv}\right|^2.
\]
Let \(P_i^+,P_i^-\) be the images under \(x\) of the densities
\[
 F_K(\theta-u_i)\big[1\pm\cos(2K(\theta-u_i))\big]
 \quad\text{relative to }d\theta/(2\pi).
\]
These are nonnegative and integrate to one since \(F_K\) has
constant coefficient one and degree \(K-1\).

For any event on the first \(t\) trials, let \(G(\theta)\) be its
probability under parameter \(x(\theta)\). It extends to a
trigonometric polynomial. For real \(y\),
\[
 |G(\theta+\mathrm i y)|
 \le (|x(\theta+\mathrm i y)|+|1-x(\theta+\mathrm i y)|)^t
 =(\cosh y)^t\le e^{ty^2/2}.
\]
The first inequality sums absolute values over all strings.
The equality follows from the half-angle formulas. Shifting the
Fourier integral by \(-\mathrm i m/t\) bounds the coefficient
of frequency \(m\) by \(e^{-m^2/(2t)}\). The difference of the two
densities has frequencies of magnitude at least \(K+1\), and
the sum of its absolute Fourier coefficients is at most \(2K\).
Thus the total variation of the two prefix laws is at most
\(2K e^{-K^2/(2t)}\le B^{-3}/16\), since
\(K\ge 12\sqrt{t\log B}\) and \(K\le 24B\).
This also bounds the variation for every shorter prefix.

We next check that the pairs remain separated after mapping
the circle onto \([0,1]\). Write \(|v|_{\rm circ}\) for the distance
to zero modulo \(2\pi\). For any signs \(\epsilon_i=\pm1\) put
\[
 \tau(v)=\tfrac14(1/(2K)-|v|_{\rm circ})_+,\qquad
 \phi(x(\theta))=\sum_i\epsilon_i
   [\tau(\theta-u_i)+\tau(\theta+u_i)] .
\]
Evenness makes \(\phi\) well defined. The tents have disjoint supports
where \(|x'|\ge1/4\), so \(\phi\) is 1-Lipschitz.
At a common offset \(v\) from the tent centers, all centers other
than \(u_i\) together receive weight at most \(K-F_K(v)\) from
the translate centered at \(u_i\). Indeed, summing the Fourier
expansion over the full grid gives
\[
 \sum_{l=0}^{K-1} F_K(v+2\pi l/K)=K.
\]
This accounts for all reflected tents as well. On the support of
\(\tau\) we have \(\cos(2Kv)\ge 1/2\) and
\(F_K(v)\ge 8K/9\), the latter by the sine ratio formula for
the geometric sum. Consequently
\[
 \epsilon_i\int\phi\,d(P_i^+-P_i^-)/2
 \ge \int\tau(v)\big[\tfrac32 F_K(v)-K\big]\frac{dv}{2\pi}
 \ge \frac1{96\pi K}.
\]

Draw \(z_i\) independently and uniformly on \([-1/2,1/2]\), and use
the random mixing distribution
\[
    P_z=\frac1M\sum_i\left(
           \frac{1+z_i}{2}P_i^+ +
           \frac{1-z_i}{2}P_i^-\right).
\]
Taking signs according to \(z_i-z_i'\) gives
\[
 W_1(P_z,P_{z'})\ge \frac{ch}{M}\norm{z-z'}_1,
\]
since \(K^{-1}\asymp h\). The bound also holds directly for \(t=0\).
A nearest member of this family thus converts any distribution
estimate into a vector estimate with \(\ell_1\) loss at most
\(CM/h\) times the Wasserstein loss.
A measurable nearest point can be taken by
minimizing the continuous loss over the compact parameter cube,
breaking ties lexicographically.

In sampling from \(P_z\), first draw a uniform pair index, then
a sign selecting \(P_i^+\) or \(P_i^-\) with the displayed probabilities.
Neither label is given to the algorithm.
At \(t=0\) the sign determines the mean and the first trial
already crosses the threshold. Generate for all \(B\) potential subjects their pair indices
and their first \(t\) outcomes. Denote this array by \(F\).
These variables may be included in an augmented transcript for
analysis. Subjects are assigned in recruitment order. When a subject
is sampled for the \((t+1)\)st time, include its sign in the
transcript as well. The algorithm still acts on the original history.
For each fixed \(z\), the latent signs of the potential subjects
are independent conditional on \(F\). For a subject in pair \(i\),
the posterior odds of \(P_i^+\) versus \(P_i^-\) are
\[
      \frac{1+z_i}{1-z_i}\,
      \frac{\Prb_{P_i^+}\{\text{subject's prefix}\}}
           {\Prb_{P_i^-}\{\text{subject's prefix}\}} .
\]
All prefixes have positive probability. Once the sign is revealed,
the conditional law of every further outcome from the subject is
independent of \(z\).

Let \(L_z\) denote the law of the augmented transcript, which
includes only the revealed signs. Let \(T_i\) count the subjects
in pair \(i\) sampled more than \(t\) times.
For \(\delta>0\) and \(z'=z+\delta e_i\) in the cube, compare \(L_z\) first with a
hybrid law that draws \(F\) under \(z\) and uses the conditional law
under \(z'\) thereafter. Each newly revealed sign from pair
\(i\) has a log odds change of magnitude at most \(3\delta\), uniformly
over its prefix. Its conditional divergence is at most \(C\delta^2\)
by Taylor's theorem since the second derivative of
\(\log(1+\exp(x))\) is at most \(1/4\). For fixed \(z\), given \(F\), the history before
the first crossing for this subject uses only algorithmic randomness
and other subjects' data beyond their prefixes. It gives no further
information about this subject's sign. The chain rule therefore bounds divergence from
\(L_z\) to the hybrid by \(C\delta^2\E_z T_i\).
The hybrid and \(L_{z'}\) use identical conditional laws given \(F\).
By the prefix variation bound and subadditivity over \(B\) subjects,
their total variation is at most \(B\cdot B^{-3}/16\). Hence
\[
       \TV(L_z,L_{z'})\le B^{-2}/16+C\delta\sqrt{\E_z T_i}.
\]

Integrate this inequality over \(z\) in
\(D_i=\{z\in[-1/2,1/2]^M:z_i\le1/2-\delta\}\), and sum in \(i\).
Since \(\sum_i T_i\le N\), Cauchy--Schwarz gives
\[
   \sum_i\int_{D_i}\TV(L_z,L_{z+\delta e_i})\,dz
        \le M/16+C\delta\sqrt{MN}.
\]
Choose \(\delta=c\min\{1,\sqrt{M/N}\}\) (take \(\delta=c\) if
\(N=0\)) so that the right side is
at most \(M/4\) and \(\delta\le1/2\).
For a pair \(z,z'\) the sum of the two expected absolute errors
in coordinate \(i\) is at least
\(\delta(1-\TV(L_z,L_{z'}))\), by integrating against the common
part of the two laws. Integration over \(D_i\) counts each error
at most twice. As \(|D_i|=1-\delta\), summing yields integrated
\(\ell_1\) error at least \(\delta M/8\). The Wasserstein bound
follows, with a prior independent of \(N\).
\end{proof}

\subsection{A common prior for the missing ranges}

\begin{proof}[Proof of the lower bound in Theorem~\ref{th:depth}]
Put \(k=r+1\), \(L=\log B\) and
\(\rho=(BL)^{-a_r}\). First suppose \(B\) is sufficiently
large and \(r\le\lceil\log_2\log B\rceil\). We choose the thresholds so that each missing range limits the number of subjects who can cross its lower endpoint. The limits vary with the threshold to keep the single-threshold lower bounds on a common scale. Define deterministic
integer thresholds by
\[
 t_0=0,\qquad h_j=(1\vee(t_jL))^{-1/2},\qquad
 t_{j+1}=\lfloor B\rho^2/h_j\rfloor\quad(0\le j<r),
 \qquad t_{r+1}=B .
\]
The thresholds are nondecreasing by monotonicity of the recursion.
Since \(B\rho^2\ge1\) for large \(B\), induction gives
\[
 h_j\ge(BL\rho^2)^{-(1-2^{-j})}\ge\rho
 \quad(0\le j\le r),
\]
where the last bound is equality for the displayed power at \(j=r\).
In particular \(t_r\le\rho^{-2}\le B\).
Let \(E_j\) be the event that no final count lies in
\((t_j,t_{j+1}]\). On every run at least one \(E_j\) occurs.
On \(E_j\), a subject measured more than \(t_j\)
times must finish above the upper endpoint of the empty range. The budget therefore bounds the number of such subjects by
\[
 N_j=\lfloor B/(t_{j+1}+1)\rfloor\le h_j/\rho^2
       \quad(j<r),\qquad N_r=0 .
\]

For each \(0\le j\le r\) independently take the prior in
Lemma~\ref{le:threshold} at \(t_j\), writing its law as
\(P^{(j)}_{z_j}\), with \(M_j=\lceil1/h_j\rceil\) coordinates
in \(z_j\). Use the joint prior
\[
 P_z=\frac1k\sum_{j=0}^r (S_j)_\# P^{(j)}_{z_j},
 \qquad S_j(x)=(j+x)/k ,
\]
where \((S_j)_\#\) denotes pushforward. Disjoint interiors and
equal block masses give, by integration of cumulative functions,
\[
 W_1(P_z,P_{z'})=\frac1{k^2}\sum_j
 W_1(P^{(j)}_{z_j},P^{(j)}_{z'_j})
 \ge\frac{c}{k^2}\sum_j\frac{h_j}{M_j}
                  \norm{z_j-z'_j}_1 .
\]
Choose a nearest member of this compact family to the estimate
as in the lemma, with parameter \(\widehat z\). The right side
with \(z'=\widehat z\) is at most twice the original loss.

Let \(p_j=\int\Prb_z(E_j)\,dz\), integrating over the full product
cube of volume one. Thus \(\sum_jp_j\ge1\). The threshold lemma
alone bounds unconditional loss, while the cap \(N_j\) here only
holds on \(E_j\). We retain that event inside the comparison of
transcripts. Specifically, for every
\(j\) with \(p_j\ge1/(2k)\) we prove
\begin{equation}\label{eq:miss}
 \int\E_z[\one_{E_j}\norm{\widehat z_j-z_j}_1]\,dz
 \ge c M_j p_j^2\,\rho/h_j .
\end{equation}
Fix \(j\). Truncate the algorithm immediately before it would
sample a \((N_j+1)\)st distinct subject beyond \(t_j\), recording
an abort flag. On aborted paths declare \(E_j\) false and define
the estimate arbitrarily. Every such crossing would preclude
\(E_j\) in the original experiment by the budget bound above.
Consequently the joint law restricted to \(E_j\) is unchanged. The truncated experiment now satisfies the cap on every run, so we can compare transcript laws without conditioning on the absence event.

Realize each subject by drawing a uniform block
index \(b\) and a latent mean \(x\) from its unscaled block law.
An observation of mean \(S_b(x)\) can be generated from a fresh
Bernoulli trial of mean \(x\) by returning one with probability
\(b/k\), returning the trial with probability \(1/k\), and
returning zero otherwise, using independent choices.
For the truncated experiment augment the transcript by the block
indices and, within block \(j\), the unscaled prefixes, pair
indices and crossing signs used in the lemma. The algorithm
sees only its original observations. For a shift of coordinate
\(i\) in block \(j\) by \(\delta>0\), write \(e_{ji}\) for the
corresponding unit vector and \(L_z^*\) for the augmented law.
The hybrid argument of Lemma~\ref{le:threshold} gives
\[
 \TV(L_z^*,L_{z+\delta e_{ji}}^*)
 \le B^{-2}/16+C\delta\sqrt{\E_z T_{ji}},
 \qquad \sum_i T_{ji}\le N_j ,
\]
where \(T_{ji}\) counts crossings in pair \(i\) of block \(j\).
Indeed, at most \(B\) unscaled prefixes change law, each by at
most \(B^{-3}/16\) in variation. Conditional on the prefixes
and indices, only the newly revealed signs in that pair
contribute divergence, at most \(C\delta^2\) each. The simulation
choices and all other blocks have unchanged conditional kernels.

Let \(D_{ji}\) be the product cube with \(z_{ji}\le1/2-\delta\).
The common part of the two transcript laws assigns \(E_j\) mass
at least \(\Prb_z(E_j)-\TV(L_z^*,L_{z+\delta e_{ji}}^*)\).
On that common part the two absolute coordinate errors sum to
at least \(\delta\). Integrating over \(D_{ji}\) omits at most
\(\delta\) from the integral of \(\Prb_z(E_j)\), and counts each
error at most twice after translation. Summing in \(i\) and
applying Cauchy--Schwarz therefore gives
\[
 2\int\E_z[\one_{E_j}\norm{\widehat z_j-z_j}_1]\,dz
 \ge\delta M_j\left(p_j-\delta-B^{-2}/16
                  -C\delta\sqrt{N_j/M_j}\right).
\]
Take \(\delta=c_1p_j\rho/h_j\). Since \(h_j\ge\rho\) and
\(N_j/M_j\le h_j^2/\rho^2\), an absolute sufficiently small
\(c_1>0\) makes the parenthesis at least \(p_j/2\) for all
sufficiently large \(B\), using \(p_j\ge1/(2k)\).
This proves \eqref{eq:miss}, including \(N_j=0\).

For \(\mathcal J=\{j:p_j\ge1/(2k)\}\) we have
\(\sum_{j\in\mathcal J}p_j\ge1/2\). In the nearest-member bound
each block contributes a separate nonnegative term, which we can
restrict to its own event \(E_j\) even when the events overlap.
Thus \eqref{eq:miss} and Cauchy--Schwarz give
\[
\begin{aligned}
 \int \E_z W_1(\widehat P,P_z)\,dz
 &\ge \frac{c}{k^2}
   \sum_{j\in\mathcal J}\frac{h_j}{M_j}
   \int\E_z[\one_{E_j}\norm{\widehat z_j-z_j}_1]\,dz\\
 &\ge \frac{c\rho}{k^2}\sum_{j\in\mathcal J}p_j^2
 \ge \frac{c\rho}{4k^3}.
\end{aligned}
\]
For \(r>\lceil\log_2\log B\rceil\),
\(B^{1/3-a_r}\) is bounded by an absolute constant, so the
measurement lower bound of Theorem~\ref{th:main} suffices.
It also covers bounded \(B\) after decreasing the constant.
The middle inequality follows by inclusion of the design classes.
\end{proof}

\section{Designs with a limited number of replication counts}\label{app:common}

\subsection{Estimating separate bands of moments}

For the lower bound in Proposition~\ref{prop:common}, restrict
any admissible policy to binary histories. It remains admissible
with the same length constraint, and removing the recruitment cap
can only decrease the minimax risk. Theorem~\ref{th:depth} therefore
gives the measurement term, with a constant depending only on \(r\).
The direct-sampling argument of Section~\ref{sec:sequential} gives
the other term under the same Bernoulli restriction.

We use the transformed law \(G\), the extension \(H\) of a
count statistic and the weighted moment fit of
Section~\ref{sec:one}. With several lengths, each group
estimates a separate band of moments.

\begin{proof}[Proof of the upper bound in Proposition~\ref{prop:common}]
Fix \(r\) and take \(B\) sufficiently large depending on \(r\).
Write \(L=\log B\), \(\rho=(BL)^{-a_r}\) and
\(U=BL\rho^2\). The cutoff orders are
\[
 K_j=U^{1-2^{-j}}\quad(0\le j\le r).
\]
Thus \(K_0=1\), \(K_r=1/\rho\) and \(K_j^2=UK_{j-1}\).
For group \(j=1,\ldots,r\), use
\[
 t_j=\left\lceil D_r K_j^2/L\right\rceil,\qquad
 m_j=\left\lfloor B/(r t_j)\right\rfloor,\qquad
 D_r=24\cdot 2^r.
\]
Recruit \(m_j\) new subjects for \(t_j\) trials each. The total
cost is at most \(B\) and the number of subjects is no larger.
Since \(K_1/L\to\infty\) and \(K_r^2=o(B)\), for large \(B\)
we have \(K_j\le t_j/2\) and \(m_j\ge B/(2rt_j)\) throughout.

All groups estimate moments of the same transformed law \(G\).
Group \(j\) averages the extended statistics for integer orders
\(K_{j-1}<l\le K_j\), with order one included in the first group. Write \(I_j\) for this set of orders.
Convexity bounds \(e^{4l^2/t_j}\) by the chord between squared
orders zero and \(K_j^2\), hence
\[
 \sum_{l\in I_j}\frac{e^{4l^2/t_j}}{l^2}
 \le \frac{C}{K_{j-1}}+\frac{e^{4L/D_r}}{K_j}
 \le \frac{C'}{K_{j-1}} .
\]
Indeed \(K_j/K_{j-1}=U^{2^{-j}}\ge (BL)^{2^{-r}/3}\)
and \(4/D_r=2^{-r}/6\). The expected weighted squared moment
error of group \(j\) is therefore at most
\[
 \frac{C}{m_jK_{j-1}}
 \le C_r\frac{K_j^2}{BLK_{j-1}}=C_r\rho^2.
\]
Use the measurable moment fit of Section~\ref{sec:one} through order \(\lfloor K_r\rfloor\)
on the combined estimates, followed by the inverse transformation.
The moment comparison gives expected loss
at most \(C/\lfloor K_r\rfloor+C_r\rho\le C_r'\rho\).

It remains to impose the recruitment cap. In the construction with
budget \(B\), each \(K_j^2\ge K_1^2=BL\rho^2\), so
\[
 \sum_{j=1}^r m_j
 \le \sum_{j=1}^r \frac{BL}{rD_rK_j^2}
 \le \rho^{-2}/D_r.
\]
Let \(b\) be the largest integer in \([2,B]\) satisfying
\((b\log b)^{2a_r}\le n\). Use the same construction with \(b\)
in place of \(B\), hence at most \(n\) subjects and at most \(B\)
observations. If \(b=B\) this gives the claimed measurement term.
If \(b<B\), maximality and
\((b+1)\log(b+1)\le 4b\log b\) give
\((b\log b)^{-a_r}\le4^{a_r}n^{-1/2}\).
If there is no such \(b\), or if \(b\) is below the construction's
threshold, then \(n\) or \(B\) is bounded in terms of \(r\).
A point mass at zero has risk at most one in these cases.
\end{proof}

\paragraph{Dependence allowed by the moment estimator.}
The fixed-\(r\) upper bound only needs a conditional moment
assumption. Keep the iid latent means and the deterministic
assignment above. Fix the order of all measurements in advance.
Given all the means and all observations earlier in this order,
let each measurement on subject \(i\) have conditional mean
\(\theta_i\) and conditional variance at most one almost surely. For each estimated moment, its squared
error is the square of a function affine in every measurement
separately. Replace the measurements in reverse chronological
order, using fresh independent uniforms to generate Bernoulli
variables with the corresponding transformed means. Conditional on
all the means, the preceding observations and the uniforms already
used for later times, the same one-coordinate inequality applies.
The squared error is nonnegative, so the comparison is valid even
before its integrability has been established. The final Bernoulli
experiment has the second-moment bound proved above. This argument
uses the fixed allocation of the moment estimator and need not
apply to the paired empirical distributions in Section~\ref{sec:pair}.

\subsection{The allocation for a growing number of lengths}\label{app:uniform}

\begin{proof}[Proof of the uniform upper bound in Theorem~\ref{th:depth}]
Assume first that \(B\) is sufficiently large and \(r\le\lceil\log_2\log B\rceil\).
Set
\[
\begin{gathered}
\epsilon=(8/B)^{a_r},\qquad u=\epsilon^{1/(1-2^{-r})},\\
h_0=1,\qquad h_j=(8^{r-j}u h_{j-1})^{1/2}
        \quad(1\le j\le r).
\end{gathered}
\]
Since \(8^{r-1}u\le C(\log B)^3 B^{-1/3}<1\), we have \(h_1<h_0\).
For \(j\ge2\), \((h_j/h_{j-1})^2=h_{j-1}/(8h_{j-2})\), so the
\(h_j\) decrease.
Taking logarithms in the recursion yields
\[
   h_r=u^{1-2^{-r}}8^{\sum_{i=0}^{r-1}i2^{-i-1}},
             \qquad \epsilon\le h_r\le8\epsilon .
\]
For \(j=1,\ldots,r\), assign \(t_j=\lceil h_j^{-2}\rceil\)
observations each to \(m_j=\lceil \epsilon^{-2} h_{j-1}4^{r-j}\rceil\)
fresh subjects. Since \(\epsilon\le h_r\le h_{j-1}\le1\), both
unrounded values are at least one, giving
\[
 \sum_{j=1}^r m_j t_j
   \le 4\epsilon^{-2}u^{-1}\sum_{j=1}^r 2^{-(r-j)}
   \le 8\epsilon^{-2}u^{-1}=B .
\]
The last equality uses \(a_r(2+1/(1-2^{-r}))=1\).
Each \(t_j\ge1\), so the same bound limits recruitment to \(B\) subjects.
Rounding the lengths up preserves their order and gives at most \(r\)
distinct final lengths.
For a subject at level \(j\), let \(U\) be its clipped average
and \(V\) the clipped average of the first \(t_{j-1}\) observations,
with \(V=0\) for \(j=1\). Add the empirical averages of
\(\delta_U-\delta_V\) to \(\delta_0\). The first subtraction cancels the initial point mass. At each later level the clipped prefix mean has the law of the preceding level's clipped mean, so the sum telescopes in expectation to the
law of a clipped average at level \(r\), within \(h_r\) of \(P\).
Moreover \(\E|U-V|\le2h_{j-1}\), also at \(j=1\). Thus
\eqref{eq:scalar} bounds the fluctuation at level \(j\) by
\(\sqrt{2h_{j-1}/m_j}\le\sqrt2\,\epsilon\,2^{-(r-j)}\).
The sum is at most \(2\sqrt2\,\epsilon\). With grid mesh at most
\(\epsilon\), the projection argument of \eqref{eq:project} gives
risk \(O(\epsilon)\) uniformly in \(r\).
For larger \(r\), the design at \(\lceil\log_2\log B\rceil\)
already attains \(O(B^{-1/3})\). The bounded values of \(B\) only
change the constant.
\end{proof}

We now derive Corollary~\ref{co:depth} from Theorem~\ref{th:depth}.
\begin{proof}
The exponent deficit is
\(1/3-a_r=2^{-r}/(3(3-2^{1-r}))\).
For all sufficiently large \(B\), taking
\(r=\lceil\log_2\log B\rceil\) bounds \(B^{1/3-a_r}\) by an absolute
constant. The preassigned construction in Theorem~\ref{th:depth}
therefore suffices for any large enough \(A\).
Conversely, \(R_{\rm ad}^{[r]}(B,B)\le A B^{-1/3}\) and the lower bound
in that theorem imply, writing \(L=\log B\),
\[
 \exp\!\left(\tfrac19 2^{-r}\log B\right)
 \le B^{1/3-a_r}\le (A/c)(r+1)^3 L^{a_r}.
\]
We need only consider \(r\le\lceil\log_2\log B\rceil\), for which
the right side is \(O_A(L^2)\).
Taking logarithms gives \(2^{-r}\log B=O_A(\log\log B)\),
so \(r\ge\log_2\log B-\log_2\log\log B-O_A(1)\).
\end{proof}

\subsection{Two and three lengths in the uniform construction}\label{app:examples}

The following examples use the recursion in Appendix~\ref{app:uniform}, whose risk bound has a constant independent
of \(r\). The moment estimator in Appendix~\ref{app:common} gives the sharper
logarithmic factor for fixed \(r\).
For both examples below, assume \(B\) lies in the sufficiently
large regime of the uniform construction. The design with two final lengths
has the following counts, with ceilings taken componentwise.
\[
\begin{gathered}
(t_1,t_2)=\left\lceil((8u)^{-1},8^{-1/2}u^{-3/2})\right\rceil,\\
(m_1,m_2)=\left\lceil\epsilon^{-2}(4,\sqrt{8u})\right\rceil .
\end{gathered}
\]
With three final lengths the corresponding counts are
\[
\begin{gathered}
(t_1,t_2,t_3)=
 \left\lceil(8^{-2}u^{-1},8^{-2}u^{-3/2},8^{-1}u^{-7/4})\right\rceil,\\
(m_1,m_2,m_3)=
 \left\lceil\epsilon^{-2}(16,32\sqrt u,8u^{3/4})\right\rceil .
\end{gathered}
\]
The finite geometric sum in the budget calculation bounds their respective costs
by \(3B/4\) and \(7B/8\).

\section{Multivariate distributions of means}\label{app:multi}

We extend the experiment of Section~\ref{sec:pair} to a fixed
dimension \(d\ge1\). Each observation is a vector in \(\R^d\) and
costs one unit of the budget. The iid subject laws \(Q\) satisfy
\[
 \theta=\int x\,dQ(x)\in K=[0,1]^d,\qquad
 \int\norm{x-\theta}_2^2\,dQ(x)\le d\quad\text{almost surely}.
\]
We retain the independent conditional streams and the pathwise
limits \(n,B\). Write \(R_d(n,B)\) for the minimax expected \(W_1\)
loss for estimating the law of \(\theta\), using Euclidean distance
both in \(W_1\) and in the dual Lipschitz norm. Thus \(R_1=R\).
For the direct sampling error write
\[
   e_d(n)=
    \begin{cases}
       n^{-1/2},&d=1,\\
       \sqrt{(1+\log n)/n},&d=2,\\
       n^{-1/d},&d\ge3 .
    \end{cases}
\]

For unrestricted laws on the cube, the direct-observation
minimax rate \(e_d(n)\), including the planar lower bound,
is established by \citet[Theorem~4.1]{pmk}.
We give a matching-based proof of the recruitment lower bound
below. The additional term measures the cost of observing
the means only through repeated samples.

\begin{theorem}\label{th:vector}
For every \(d\ge1\) there are constants \(0<c_d\le C_d<\infty\)
such that for all \(n,B\),
\[
 c_d\big(e_d(n)\vee B^{-1/(d+2)}\big)
 \le R_d(n,B)\le
 C_d\big(e_d(n)\vee B^{-1/(d+2)}\big).
\]
The upper bound holds for a preassigned design. The lower bound
holds for adaptive sampling even if, given \(\theta\), a measurement
has independent Bernoulli coordinates of means \(\theta_i\).
\end{theorem}

In the plane the logarithm appears only in the recruitment term.
In particular, order \(\sqrt B\log B\) subjects suffice for risk
of order \(B^{-1/4}\). For comparison, a common length
\(\lfloor B/m\rfloor\) on \(m\le n\wedge B\) subjects gives the
empirical law of the clipped means an error bound of order
\(e_d(m)+\sqrt{m/B}\), by coupling each sample mean to its latent
mean. For \(d=2\) and ample recruitment, balancing these terms gives
\(O((\log B/B)^{1/4})\). This bound for the empirical estimator does not imply a
logarithmic penalty for all common-length designs.
For \(d\ge3\), choosing \(m=n\wedge\lfloor B^{d/(d+2)}\rfloor\)
already gives the order in Theorem~\ref{th:vector}.

\subsection{Paired interpolation on nested grids}

For \(d\ge2\) there is no corresponding representation of \(W_1\)
by integrated absolute differences of multivariate distribution
functions. We instead compare the masses assigned by the two means
to a sequence of grids. A pair separated by order \(2^{-j}\)
changes the interpolated masses at mesh \(2^{-l}\), \(l\le j\),
by at most order \(2^{l-j}\) in expected \(\ell_1\) distance. In the plane this factor
makes the sum over coarser grids geometric.

For \(l\ge0\) let \(G_l\) be the grid of mesh \(2^{-l}\) on \(K\).
The probability vector \(D_l(x)\) on \(G_l\) assigns to the vertices
of the grid cube containing \(x\) their multilinear interpolation
weights. Equivalently each coordinate is independently rounded to
its adjacent grid values with mean preserved. At a grid point the
coordinate remains fixed. Write \(D_l\nu=\int D_l(x)\,d\nu(x)\).

\begin{lemma}\label{le:increment}
Suppose \((U_i,V_i)_{i=1}^m\) are independent copies of a pair
in \(K\) with \(\E\norm{U_i-V_i}_2^2\le A^2 2^{-2j}\), \(j\ge0\).
For
\[
       Z=\frac1m\sum_{i=1}^m(\delta_{U_i}-\delta_{V_i})
                       -\E(\delta_{U_1}-\delta_{V_1}),
\]
we have \(\E\norm{D_jZ}_{\rm Lip}\le
 C_d A 2^{-j(1-d/2)}/\sqrt m\).
The same bound holds for \(D_jZ\) replaced by the centered empirical
difference using \(D_j(U_i)-D_{j-1}(V_i)\) when \(j\ge1\), with \(A\)
replaced by \(1+A\).
\end{lemma}

\begin{proof}
Interpolation of a coarse piecewise multilinear function on a finer
grid reproduces the function. Consequently \(D_lD_j=D_l\) for
\(l\le j\). If \(\xi\) has mass zero and is supported on \(G_j\),
a telescoping sum of interpolants of a unit Lipschitz function gives
\begin{equation}\label{eq:grid}
   \norm{\xi}_{\rm Lip}\le C_d\sum_{l=0}^j2^{-l}\norm{D_l\xi}_1 .
\end{equation}
Indeed, subtracting the value at the origin bounds the coarsest
term by the diameter of \(K\) times the sum of the absolute masses on the coarsest grid. At level \(l\ge1\) the difference
between a vertex value and its interpolation from \(G_{l-1}\)
is at most \(\sqrt d\,2^{1-l}\).
The one-dimensional interpolation weights have \(\ell_1\) Lipschitz
constant \(2^{l+1}\). Expanding the difference of the product weights
one coordinate at a time therefore yields
\[
       \norm{D_l(U)-D_l(V)}_1\le C_d 2^l\norm{U-V}_2 .
\]
By independence, the sum of coordinate variances of \(D_lZ\)
is at most \(C_d A^2 2^{2(l-j)}/m\). Cauchy--Schwarz over the
at most \(C_d2^{dl}\) vertices bounds the expected \(\ell_1\)
norm by \(C_d A2^{dl/2+l-j}/\sqrt m\). Substitution into
\eqref{eq:grid} and a geometric sum give the first assertion.
With \(D_{j-1}(V_i)\) in the difference, the coarser terms remain
unchanged. At \(l=j\) both interpolation vectors have unit
\(\ell_1\) norm, which gives the required variance bound directly.
\end{proof}

\begin{proof}[Proof of the upper bound in Theorem~\ref{th:vector}]
Theorem~\ref{th:main} covers \(d=1\). For \(d\ge2\), use the allocation
of Section~\ref{sec:allocation} with
\(J=\lceil(\log_2 B)/(d+2)\rceil\). Define \(N,b,L=b\vee J\)
as there and retain \eqref{eq:backward}. The group sizes and budget
satisfy the same bounds, since the smallest unrounded correction
group, when present, has size
\(B/(16\cdot4^J)\ge B^{d/(d+2)}/64\). The same point-mass estimator
covers bounded budgets.

Let \(U_i(t)\) be the sample mean of the first \(t\) vectors for
subject \(i\), projected onto \(K\). Conditional independence and
projection give \(\E\norm{U_i(t)-\theta^{(i)}}_2^2\le d/t\).
Replace every point mass
\(\delta_{U_i(4^j)}\) in \eqref{eq:paired} by \(D_j(U_i(4^j))\),
including in the base term. With \(P_j=\E D_j(U_i(4^j))\), the
resulting signed estimate has expectation \(P_L\) on \(G_L\).
Coupling a rounded sample mean to its subject mean gives
\(W_1(P_L,P)\le 2\sqrt d\,2^{-L}\).

The base average has expected dual distance \(O_d(e_d(N))\) from
\(P_b\). Indeed, independently rounding the \(N\) means produces
an empirical measure of \(N\) iid draws from \(P_b\). Conditioning
on the means gives the base average, and convexity can only reduce
the expected error. For \(d=2\) we use the distribution-free bound in
\citet[Theorem~3 and (12)]{bl}. For \(d>2\), round the empirical
measure and its law to a grid of mesh comparable to \(N^{-1/d}\).
At each coarser level \(l\) the expected \(\ell_1\) error of the
mass vector is at most \(C_d2^{dl/2}/\sqrt N\) by the coordinate
variance bound. Summing in \eqref{eq:grid} and adding the rounding
error gives \(O_d(N^{-1/d})\).

The two means in each correction satisfy
\[
 \E\norm{U_i(4^j)-U_i(4^{j-1})}_2^2\le 10d\,4^{-j}
\]
by their respective squared errors about the same subject mean.
Lemma~\ref{le:increment} and the triangle inequality bound the
total expected fluctuation of the corrections by
\[
 C_d\sum_{j=b+1}^{L}\frac{2^{-j(1-d/2)}}{\sqrt{m_j}}
 \le C_d\frac{2^{Jd/2}}{\sqrt B}\sum_{k\ge0}2^{-k(d/2-1/4)}
 \le C_d B^{-1/(d+2)}.
\]
In particular, for \(d=2\) the contribution of grid \(l\le j\)
in the lemma is \(O(2^{l-j}/\sqrt{m_j})\), and the resulting
bounds for successive corrections decrease as \(2^{-3k/4}\)
from the finest level. Neither sum introduces a logarithm.
Minimizing the dual Lipschitz distance over the probability simplex
on \(G_L\) at most doubles the error about the feasible law \(P_L\).
Since
\(e_d(N)\le C_d(e_d(n)+B^{-1/(d+2)})\), this proves the bound.
\end{proof}

\subsection{Lower bounds in the vector experiment}

\begin{proof}[Proof of the lower bound in Theorem~\ref{th:vector}]
It suffices to consider \(d\ge2\) and product Bernoulli observations
conditional on the mean. The simulation from \(n\) exact means in
Section~\ref{sec:sequential} applies coordinatewise. The prior with
\(2n\) atoms and the cancellation of the common observed atoms use
only the dual norm. Hence \eqref{eq:posterior} holds for every law
\(H\) on the cube, with \(n\le k\le2n\). In dimension two take \(H\) uniform
on the square and apply the Ajtai--Koml\'os--Tusn\'ady matching
lower bound~\citep{akt} in the expectation form given in
\citet[eq.~(1)]{bl} for \(k\ge2\). At \(k=1\) the expected
distance between two independent uniform points is positive.
In dimension \(d\ge3\) take \(H\) uniform on the
cube. Every point of the first sample must move at least as far as
its nearest neighbor in the second. By the union bound this distance
exceeds \(c_d k^{-1/d}\) with probability at least \(1/2\).
These choices prove the term \(c_d e_d(n)\).

For the measurement term take \(q=\lceil B^{1/(d+2)}\rceil\) and
\(M=q^d\) centers in \([1/4,3/4]^d\) spaced \(1/(2q)\) apart along each
axis. Give \(P_\omega\) mass \(1/M\) at each
\(x_i+\omega_i a e_1\), where \(e_1\) is the first coordinate vector,
\(a=c/q\) and \(0<c\le1/8\). The same separation of \(2a\) gives the
lower bound \(2au/M\) on \(W_1\) for sign vectors at Hamming distance
\(u\). With center indices revealed, flipping bit \(i\) changes only
the first coordinate of observations from center \(i\).
Thus \eqref{eq:flip} holds with \(T_i\) counting vector observations
from that center. Its average over signs and centers is at most
\(Ca^2 B/M\le Cc^2\). For sufficiently small \(c\), the sign test
and nearest-law decoder in Section~\ref{sec:sequential} give risk at
least \(a/4\), of order \(B^{-1/(d+2)}\).
\end{proof}

\section{Simulation details}\label{app:prefix-comparison}

\subsection{Common sample size and measurement cost}\label{app:fixed}

For Figure~\ref{fig:cdf}, take \(n=256^2\) and \(B=256^3\) in
Section~\ref{sec:allocation}. All \(n\) subjects supply 64 observations.
Successive extensions quadruple the length for \(2^{10},362,128,45\)
and 16 subjects, respectively. Write \(C\) for the actual cost, counting
only new observations at each extension. Under even allocation each of the \(n\) subjects receives 97 trials, with one extra trial
for \(C-97n\) subjects.

Tables~\ref{tab:prefix-comparison} and~\ref{tab:mcse} compare estimates
that require no model for the conditional measurement law. For each simulated subject with mean \(\theta\), we generate
independent Bernoulli trials with success probability \(\theta\). The even design uses the empirical CDF of the
sample means. The other three estimates use the same nested records. At level \(j\),
the paired and disjoint corrections both use the first \(m_j\) subjects
for the longer means. For the shorter means the paired correction in
\eqref{eq:paired} uses their prefixes, while the disjoint correction
uses subjects \(m_j+1,\ldots,2m_j\), whose records end at \(t_{j-1}\).
The last estimate uses the empirical distribution of the 16 longest-record means.

All four estimates use linear rounding at mesh \(1/256\)
and the signed estimates use the same minimum-distance projection.
We take the lower \(L^1\) isotonic fit of the signed cumulative
masses on the grid cells. In increasing cell order, insert each
value twice into a max-heap, remove one maximum and record
the new maximum. Take suffix minima of the recorded values
and clip to \([0,1]\). The calculation uses integer arithmetic
on a common denominator before normalization.

For each population we simulated \(2{,}048\) independent repetitions.
We drew the first \(2{,}048\) subjects individually and extended their
records by independent binomial increments conditional on their means.
For the remaining base records and the even allocation, we sampled
count histograms from the corresponding multinomial laws.
Throughout this appendix the Monte Carlo standard error of a mean
is the sample standard deviation divided by the square root of the
number of repetitions. The replication files specify the random streams
and give the unrounded results.

\begin{table}[!htb]
\centering
\caption{Mean \(W_1\) error for \(65{,}536\) subjects and \(6{,}401{,}536\) Bernoulli trials.
The three nested estimates use the same observations. All four methods use the same grid and rounding rule.
Bold marks the smallest mean in each row. Each discrete law assigns equal mass to its atoms.
In the lower block the atoms are \((2k-1)/(2K)\) for \(k=1,\ldots,K\).}
\label{tab:prefix-comparison}
\begin{tabular*}{\textwidth}{@{\extracolsep{\fill}}lcccc@{}}
\toprule
& Even allocation & \multicolumn{3}{c}{Nested allocation}\\
\cmidrule(lr){2-2}\cmidrule(l){3-5}
Law of \(\theta\) & Empirical CDF & Paired prefixes & Disjoint groups & Longest only\\
\midrule
Point mass at \(1/2\) & \(0.0403\) & \(0.00339\) & \(0.00344\) & \(\mathbf{0.00156}\)\\
\(\{3/8,5/8\}\) & \(0.0390\) & \(\mathbf{0.00466}\) & \(0.0465\) & \(0.0255\)\\
\(\{1/8,7/8\}\) & \(0.0275\) & \(\mathbf{0.00383}\) & \(0.131\) & \(0.0749\)\\
Uniform on \([0,1]\) & \(\mathbf{0.00311}\) & \(0.00878\) & \(0.124\) & \(0.0786\)\\
\midrule
\(K=2\) & \(0.0354\) & \(\mathbf{0.00434}\) & \(0.0894\) & \(0.0493\)\\
\(K=4\) & \(0.0329\) & \(\mathbf{0.00554}\) & \(0.117\) & \(0.0675\)\\
\(K=8\) & \(0.0269\) & \(\mathbf{0.00720}\) & \(0.120\) & \(0.0731\)\\
\(K=16\) & \(0.0155\) & \(\mathbf{0.00844}\) & \(0.123\) & \(0.0747\)\\
\(K=32\) & \(\mathbf{0.00820}\) & \(0.00918\) & \(0.124\) & \(0.0761\)\\
\bottomrule
\end{tabular*}
\end{table}

\begin{table}[!htb]
\centering
\caption{Monte Carlo standard errors (in units of \(10^{-6}\)) of the mean \(W_1\) distances in Table~\ref{tab:prefix-comparison}.}
\label{tab:mcse}
\begin{tabular*}{\textwidth}{@{\extracolsep{\fill}}lcccc@{}}
\toprule
& Even allocation & \multicolumn{3}{c}{Nested allocation}\\
\cmidrule(lr){2-2}\cmidrule(l){3-5}
Law of \(\theta\) & Empirical CDF & Paired prefixes & Disjoint groups & Longest only\\
\midrule
Point mass at \(1/2\) & \(2.6\) & \(25\) & \(26\) & \(6.4\)\\
\(\{3/8,5/8\}\) & \(2.5\) & \(26\) & \(700\) & \(430\)\\
\(\{1/8,7/8\}\) & \(15\) & \(24\) & \(2100\) & \(1300\)\\
Uniform on \([0,1]\) & \(11\) & \(21\) & \(1200\) & \(740\)\\
\midrule
\(K=2\) & \(7.0\) & \(23\) & \(1400\) & \(830\)\\
\(K=4\) & \(2.9\) & \(23\) & \(1300\) & \(830\)\\
\(K=8\) & \(1.8\) & \(24\) & \(1200\) & \(780\)\\
\(K=16\) & \(1.7\) & \(23\) & \(1200\) & \(750\)\\
\(K=32\) & \(2.8\) & \(21\) & \(1200\) & \(730\)\\
\bottomrule
\end{tabular*}
\end{table}

For Figure~\ref{fig:cdf} we interpolate quantile \(p\) linearly at rank \(1+(R-1)p\) among \(R\) sorted values at each point.

In the last correction \(U,V\) use \(4^8\) trials and the first \(4^7\) of these.
For disjoint groups the latent probabilities differ half the time. Direct binomial summation gives \(\E|U-V|\) of \(0.00261\)
for paired prefixes and \(0.127\) for disjoint groups. By \eqref{eq:scalar},
\(\sqrt{\E|U-V|/16}\) bounds the expected fluctuation of this correction.
The errors in Table~\ref{tab:prefix-comparison} also depend on the earlier
corrections and the final projection.

For the five midpoint populations the largest mean error is
\(0.00918\) for pairing and \(0.0354\) for the even empirical CDF.
Pairing has smaller error through \(K=16\). At \(K=32\) the even empirical CDF has smaller error. As \(K\) grows, spreading individual atoms by measurement noise has less effect on the CDF.
Indeed, integrating the distance to the midpoint of each subinterval shows
that the \(K\)-point population is only \(1/(4K)\) away from uniform in \(W_1\).

\begin{samepage}
For uniform \(p\), the count \(Z\) in \(t\) trials is uniform on \(\{0,\ldots,t\}\) by binomial integration.
Before rounding, the population bias is
\[
 W_1\big(\mathcal L(Z/t),\mathcal L(p)\big)
 =\sum_{k=0}^t\int_{k/(t+1)}^{(k+1)/(t+1)}|k/t-u|\,du
 =\frac{2t+1}{6t(t+1)} .
\]
Thus the bias is of order \(t^{-1}\), smaller than the general \(t^{-1/2}\) bound.
\end{samepage}

When every subject has the same success probability \(p\), the distance from any empirical distribution of
means to the target is the average of their absolute deviations from \(p\).
For the longest records, before rounding, its expectation is therefore
\(\E|Z/t-p|\) for \(Z\sim\mathrm{Bin}(t,p)\), regardless of how many such records
there are. At \(p=1/2\), linear rounding preserves this distance because
\(p\) is a grid point. There is no uncertainty about the relative frequencies
of different subject types.
In a separate check with \(2^{16}\) repetitions, disjoint groups had
a mean distance \(2.05\times10^{-5}\) higher than paired prefixes
(standard error \(7.0\times10^{-6}\)).

\subsection{Using the full measurement budget}\label{app:decimal}

\begin{figure}[!htb]
\centering
\includegraphics[width=.94\linewidth]{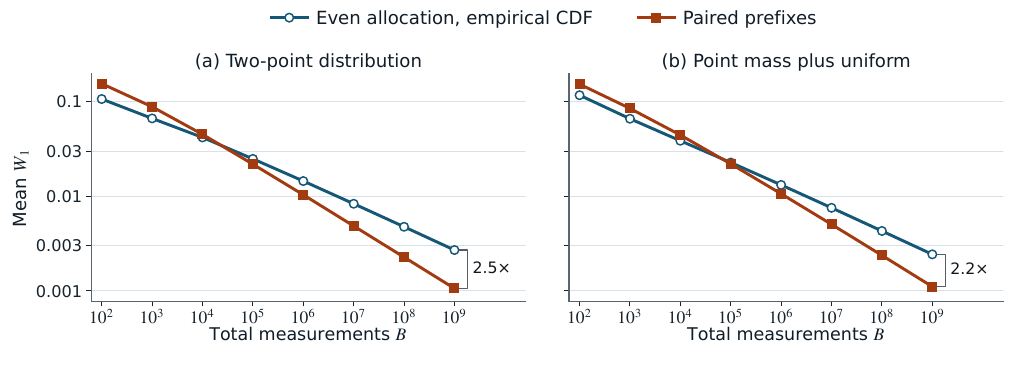}
\caption{Error on the two populations in Table~\ref{tab:decade}. The atoms in panel (a) are \(3/8\) and \(5/8\).
Panel (b) mixes a point mass at \(1/3\) with the uniform law in equal proportions. Brackets give the ratio of mean errors
(even over paired) at the last budget.}
\label{fig:original}
\end{figure}

At each budget in Figures~\ref{fig:budget} and~\ref{fig:original}, both designs spend the same amount, with no
separate charge for recruitment. At small budgets the conservative factor
\(1/16\) in \eqref{eq:backward} can leave the last correction empty.
We keep the geometric ratio and choose a common scale to spend \(B\)
measurements. Let \(L=\lfloor\log_8 B\rfloor\), \(t_j=4^j\) and
\(w_j=8^{-j/2}\). Start each subject at length one. For \(1\le j\le L\)
we extend the first \(m_j\) subjects to length \(t_j\), where
\[
 \lambda=\frac{B}{1+\sum_{j=1}^L w_j(t_j-t_{j-1})},
 \qquad m_j=\lfloor\lambda w_j\rfloor,\qquad
 N=B-\sum_{j=1}^L m_j(t_j-t_{j-1}).
\]
Rounding down the correction sizes leaves \(N\ge\lambda\) subjects at the
base level. The denominator in \(\lambda\) is
\(1+(3/4)\sum_{j=1}^L 2^{j/2}\le3\cdot2^{L/2}\), so
\(\lambda w_L\ge2^L/3\). For \(B\ge100\) we have \(L\ge2\) and thus
\(m_j\ge\lambda w_j/2\). In particular the sets are nested and every
correction has at least one subject. With mesh \(4^{-L}\),
\eqref{eq:fluct} and \eqref{eq:project} give
\[
 \E W_1(\widehat P,P)
 \le C_0\left\{\lambda^{-1/2}\left(1+\sum_{j=1}^L 2^{j/4}\right)+2^{-L}\right\}
 =O(B^{-1/3}).
\]
The even design divides the same
budget among \(\lfloor\sqrt B\rfloor\) subjects, with record lengths differing by at most one.

\begin{table}[!htb]
\centering
\caption{Mean \(W_1\) distances for the two closer atoms and the mixture in Figure~\ref{fig:original}. Monte Carlo standard errors in units of \(10^{-6}\) are in parentheses. Each entry uses \(8{,}192\) repetitions.}
\label{tab:decade}
\begin{tabular*}{\textwidth}{@{\extracolsep{\fill}}lcccc@{}}
\toprule
\(B\) & Two, even & Two, paired & Mixed, even & Mixed, paired\\
\midrule
\(10^2\) & \(0.107\;(310)\) & \(0.156\;(540)\) & \(0.117\;(400)\) & \(0.154\;(570)\)\\
\(10^3\) & \(0.0667\;(100)\) & \(0.0886\;(270)\) & \(0.0662\;(200)\) & \(0.0851\;(280)\)\\
\(10^4\) & \(0.0420\;(48)\) & \(0.0452\;(120)\) & \(0.0387\;(110)\) & \(0.0445\;(120)\)\\
\(10^5\) & \(0.0249\;(32)\) & \(0.0219\;(50)\) & \(0.0228\;(61)\) & \(0.0221\;(47)\)\\
\(10^6\) & \(0.0145\;(21)\) & \(0.0104\;(21)\) & \(0.0132\;(36)\) & \(0.0106\;(17)\)\\
\(10^7\) & \(0.00835\;(13)\) & \(0.00486\;(8.0)\) & \(0.00757\;(20)\) & \(0.00505\;(6.4)\)\\
\(10^8\) & \(0.00477\;(7.7)\) & \(0.00227\;(3.2)\) & \(0.00430\;(12)\) & \(0.00238\;(2.3)\)\\
\(10^9\) & \(0.00271\;(4.5)\) & \(0.00106\;(1.2)\) & \(0.00244\;(6.5)\) & \(0.00111\;(0.80)\)\\
\bottomrule
\end{tabular*}
\end{table}

For Figure~\ref{fig:original}, we use the two atoms in Figure~\ref{fig:cdf} and a mixture with half its mass at \(1/3\) and half uniform on \([0,1]\). We estimate the decay exponent by the negative slope of an unweighted
linear regression of log mean distance on log budget with an intercept.
Using all eight rows of Table~\ref{tab:decade}, the exponents are \(0.314\)
and \(0.308\) for the paired estimator on the two-point and mixed populations,
respectively, and \(0.229\) and \(0.239\) for the even empirical CDF.
These slopes describe two fixed populations over a finite range of budgets.
The rate in Theorem~\ref{th:main} concerns the worst case over populations.

\subsection{Simulation and evaluation}

In all budget experiments the grid spacing is the reciprocal of the longest record
length, so all sample means in the paired design lie on the grid. We weight each constant
interval of the signed CDF by its number \(w\) of grid cells, inserting
weight \(2w\) and removing weight \(w\) from the upper tail of the heap.
The even design uses unrounded sample means. We integrate the absolute
CDF difference between jumps, splitting also at \(1/3\) and any zero of
the difference for the mixture with an atom at \(1/3\). In Figure~\ref{fig:budget}, we split at \(0.05\) and \(0.95\) instead of \(1/3\).

We store two count histograms at each length, one for all subjects reaching
it and one for those continuing. For subjects continuing beyond 256 trials
we generate a binomial count at length 256 and independent increments
thereafter, conditional on the subject's mean. Working backwards through
lengths \(t\le256\), we add a multinomial histogram for those stopping
at \(t\), using the mixture of binomial count laws.

For \(t>1\), conditional on \(k\) successes in \(t\) trials, their locations are uniform over
the \(k\)-subsets. Thus among records with count \(k\), we draw the histogram
of counts in the first \(t/4\) trials from a multinomial with cell probabilities
\(\binom{t/4}{a}\binom{3t/4}{k-a}/\binom{t}{k}\). Iterating down to length one
preserves the dependence between each record and its prefixes.

\subsection{Dependence on the allocation}

As a check on the rescaling, we also ran the original allocation
\eqref{eq:backward} with \(n=B=8^J\). These budget caps place the
last record length exactly at \(B^{2/3}\). The base sample size is
\(N=B/8\) and the base length is one. Table~\ref{tab:budget} gives
the actual cost \(C=N+\sum_{j=1}^J m_j(t_j-t_{j-1})\) for both designs.
The even design recruits \(\lfloor\sqrt C\rfloor\) subjects. Regressing
on \(\log C\) over all seven costs gives exponents \(0.375\) and \(0.336\)
for the paired estimator and \(0.243\) and \(0.244\) for the even empirical
CDF. In particular, for the mixture the paired error falls by about half
at each eightfold increase in cost.

\begin{table}[!htb]
\centering
\caption{Mean \(W_1\) distances with the allocation in \eqref{eq:backward}. The actual cost \(C\) is rounded to three significant digits. Parentheses give Monte Carlo standard errors in units of \(10^{-6}\) over \(8{,}192\) repetitions.}
\label{tab:budget}
\begin{tabular*}{\textwidth}{@{\extracolsep{\fill}}lccccc@{}}
\toprule
\(J\) & Cost \(C\) & Two, even & Two, paired & Mixed, even & Mixed, paired\\
\midrule
\(6\) & \(6.92\times10^{4}\) & \(0.0271\;(33)\) & \(0.0308\;(110)\) & \(0.0248\;(68)\) & \(0.0346\;(100)\)\\
\(7\) & \(5.66\times10^{5}\) & \(0.0166\;(23)\) & \(0.0144\;(45)\) & \(0.0151\;(40)\) & \(0.0176\;(42)\)\\
\(8\) & \(4.61\times10^{6}\) & \(0.0101\;(15)\) & \(0.00666\;(20)\) & \(0.00914\;(25)\) & \(0.00877\;(17)\)\\
\(9\) & \(3.73\times10^{7}\) & \(0.00604\;(9.5)\) & \(0.00303\;(8.6)\) & \(0.00550\;(15)\) & \(0.00436\;(6.8)\)\\
\(10\) & \(3.01\times10^{8}\) & \(0.00363\;(5.9)\) & \(0.00137\;(3.6)\) & \(0.00329\;(8.8)\) & \(0.00214\;(2.6)\)\\
\(11\) & \(2.42\times10^{9}\) & \(0.00217\;(3.6)\) & \(0.000624\;(1.6)\) & \(0.00197\;(5.3)\) & \(0.00106\;(1.0)\)\\
\(12\) & \(1.94\times10^{10}\) & \(0.00129\;(2.1)\) & \(0.000282\;(0.64)\) & \(0.00117\;(3.1)\) & \(0.000518\;(0.39)\)\\
\bottomrule
\end{tabular*}
\end{table}

Table~\ref{tab:allocation} varies the number of subjects at the largest
cost in each experiment. At \(10^9\) measurements a quarter of the default
number reduces the two-point error from \(0.00271\) to \(0.00217\),
just below the paired error at \(10^8\). The default choice is best for
the mixture. Under the original allocation the paired estimator at \(J=11\)
has smaller mean error on both populations than the best of seven empirical
CDFs at \(J=12\).

\begin{table}[!htb]
\centering
\caption{Mean \(W_1\) distance of the even empirical CDF with \(\lfloor a\sqrt C\rfloor\) subjects at the last cost in each of Tables~\ref{tab:decade} and~\ref{tab:budget}. Parentheses give Monte Carlo standard errors in units of \(10^{-6}\) over \(1{,}024\) repetitions.}
\label{tab:allocation}
\begin{tabular*}{\textwidth}{@{\extracolsep{\fill}}lcccc@{}}
\toprule
\(a\) & Two, full budget & Mixed, full budget & Two, original & Mixed, original\\
\midrule
\(1/8\) & \(0.00236\;(37)\) & \(0.00434\;(53)\) & \(0.00113\;(18)\) & \(0.00206\;(25)\)\\
\(1/4\) & \(0.00217\;(25)\) & \(0.00325\;(35)\) & \(0.00104\;(12)\) & \(0.00157\;(18)\)\\
\(1/2\) & \(0.00231\;(18)\) & \(0.00270\;(27)\) & \(0.00110\;(8.8)\) & \(0.00130\;(12)\)\\
\(1\) & \(0.00271\;(12)\) & \(0.00244\;(17)\) & \(0.00128\;(5.9)\) & \(0.00117\;(8.8)\)\\
\(2\) & \(0.00344\;(8.5)\) & \(0.00245\;(12)\) & \(0.00164\;(4.1)\) & \(0.00117\;(6.2)\)\\
\(4\) & \(0.00458\;(5.8)\) & \(0.00280\;(9.4)\) & \(0.00219\;(2.8)\) & \(0.00134\;(4.5)\)\\
\(8\) & \(0.00631\;(3.9)\) & \(0.00346\;(6.5)\) & \(0.00301\;(2.1)\) & \(0.00165\;(3.0)\)\\
\bottomrule
\end{tabular*}
\end{table}

In Table~\ref{tab:allocation}, for \(a=1\) we reused the first \(1{,}024\) repetitions. For other choices
we drew fresh component counts at each length \(t\), using the discrete
uniform law for the uniform component and binomial probabilities for fixed
\(p\). We renormalized the latter within \(\lceil24\sqrt{tp(1-p)}\rceil+10\)
of \(\lfloor tp\rfloor\), discarding probability below \(10^{-90}\) in each case.

\subsection{Group separation and background variation}\label{app:pilot}

We varied the separation between the two groups and the fraction of subjects
outside them. With probability \(1-h\) a subject draws one of \(p,1-p\) with
equal probability. With probability \(h\) the subject draws uniformly on
\([0,1]\). Table~\ref{tab:pilot} reports all 21 populations at the three
smallest budgets, using \(1{,}024\) independent repetitions per setting.
Short records reveal more about group membership as \(p\) decreases.
Increasing the uniform fraction weakens the advantage of pairing.

\begin{table}[!htb]
\centering
\caption{Pilot ratio of mean \(W_1\) errors (even over paired). The even design uses \(\lfloor\sqrt B\rfloor\) subjects. Each column specifies \(p\), the smaller success probability. Values above one favor pairing.}
\label{tab:pilot}
\begin{tabular*}{\linewidth}{@{\extracolsep{\fill}}lcccccccc@{}}
\toprule
\(h\) & \(B\) & \(0.02\) & \(0.05\) & \(0.10\) & \(0.125\) & \(0.20\) & \(0.25\) & \(0.375\)\\
\midrule
\(0\) & \(10^2\) & \(1.38\) & \(1.28\) & \(0.95\) & \(1.00\) & \(0.85\) & \(0.85\) & \(0.69\)\\
\(0\) & \(10^3\) & \(1.87\) & \(1.48\) & \(1.22\) & \(1.12\) & \(0.97\) & \(0.91\) & \(0.77\)\\
\(0\) & \(10^4\) & \(2.26\) & \(1.84\) & \(1.47\) & \(1.41\) & \(1.16\) & \(1.09\) & \(0.95\)\\
\midrule \(0.2\) & \(10^2\) & \(1.18\) & \(1.09\) & \(0.96\) & \(0.93\) & \(0.78\) & \(0.83\) & \(0.70\)\\
\(0.2\) & \(10^3\) & \(1.42\) & \(1.32\) & \(1.11\) & \(1.04\) & \(0.95\) & \(0.85\) & \(0.75\)\\
\(0.2\) & \(10^4\) & \(1.60\) & \(1.44\) & \(1.28\) & \(1.23\) & \(1.08\) & \(1.02\) & \(0.88\)\\
\midrule \(0.5\) & \(10^2\) & \(0.96\) & \(0.92\) & \(0.86\) & \(0.86\) & \(0.77\) & \(0.80\) & \(0.72\)\\
\(0.5\) & \(10^3\) & \(1.05\) & \(1.00\) & \(0.92\) & \(0.88\) & \(0.81\) & \(0.78\) & \(0.71\)\\
\(0.5\) & \(10^4\) & \(1.18\) & \(1.15\) & \(1.04\) & \(1.01\) & \(0.92\) & \(0.88\) & \(0.80\)\\
\bottomrule
\end{tabular*}
\end{table}

After inspecting the pilot we chose \(p=0.05\) with \(h=0\) and \(0.2\)
as examples of gains at small budgets. We then simulated these two populations
with fresh random streams over the entire budget range. Each point in
Figure~\ref{fig:budget} averages \(8{,}192\) repetitions.
Regressing log mean error on log cost over all eight budgets gives decay
exponents \(0.337\) and \(0.318\) for the paired estimates and \(0.244\)
for both even empirical CDFs.

\begin{table}[!htb]
\centering
\caption{Mean \(W_1\) errors for Figure~\ref{fig:budget} and the smallest mean across seven choices of the number of subjects for the even design. Parentheses give Monte Carlo standard errors in units of \(10^{-6}\) for individual settings.}
\label{tab:full}
\begin{tabular*}{\linewidth}{@{\extracolsep{\fill}}lcccccc@{}}
\toprule
&\multicolumn{3}{c}{Two groups}&\multicolumn{3}{c}{With \(20\%\) uniform background}\\
\cmidrule(lr){2-4}\cmidrule(lr){5-7}
\(B\) & Even & Best of seven & Paired & Even & Best of seven & Paired\\
\midrule
\(10^2\) & \(0.151\,(850)\) & \(0.0883\,(880)\) & \(0.119\,(560)\) & \(0.145\,(740)\) & \(0.0967\,(740)\) & \(0.127\,(610)\)\\
\(10^3\) & \(0.0883\,(480)\) & \(0.0781\,(830)\) & \(0.0588\,(230)\) & \(0.0832\,(440)\) & \(0.0710\,(840)\) & \(0.0647\,(250)\)\\
\(10^4\) & \(0.0499\,(280)\) & \(0.0456\,(540)\) & \(0.0276\,(95)\) & \(0.0465\,(250)\) & \(0.0425\,(320)\) & \(0.0319\,(97)\)\\
\(10^5\) & \(0.0285\,(160)\) & \(0.0267\,(320)\) & \(0.0126\,(39)\) & \(0.0270\,(140)\) & \(0.0240\,(280)\) & \(0.0154\,(36)\)\\
\(10^6\) & \(0.0164\,(92)\) & \(0.0155\,(190)\) & \(0.00578\,(15)\) & \(0.0154\,(80)\) & \(0.0136\,(160)\) & \(0.00736\,(13)\)\\
\(10^7\) & \(0.00933\,(52)\) & \(0.00873\,(100)\) & \(0.00259\,(5.9)\) & \(0.00871\,(46)\) & \(0.00797\,(96)\) & \(0.00352\,(4.7)\)\\
\(10^8\) & \(0.00526\,(30)\) & \(0.00494\,(59)\) & \(0.00118\,(2.3)\) & \(0.00503\,(26)\) & \(0.00447\,(52)\) & \(0.00165\,(1.6)\)\\
\(10^9\) & \(0.00297\,(17)\) & \(0.00282\,(34)\) & \(0.000536\,(0.86)\) & \(0.00279\,(15)\) & \(0.00253\,(29)\) & \(0.000771\,(0.59)\)\\
\bottomrule
\end{tabular*}
\end{table}

Tables~\ref{tab:full} and~\ref{tab:counts} report the full comparison. For each population and budget we evaluated the empirical CDF
at \(\lfloor a\sqrt B\rfloor\) subjects for the seven values of \(a\)
in Table~\ref{tab:allocation}. These runs use \(1{,}024\) fresh repetitions
per setting, including \(a=1\). The best-of-seven columns report the
smallest observed mean. The choice uses knowledge of the simulated
population. Standard errors apply to the selected setting before accounting
for selection. For even records longer than \(4{,}096\) we used the same
binomial tail tolerance as in Table~\ref{tab:allocation}.

\begin{samepage}
At \(B=100\) the lowest errors in Table~\ref{tab:counts} occur with
80 subjects. Sixty supply one measurement each and twenty supply two.
For the two-point law, a single trial identifies the more likely group
with error probability \(0.05\). This helps explain the value of sampling
many subjects at the smallest budget. As the budget grows, the bias from
using short records becomes more important. At \(10^9\), doubling the
default sample size gives the smallest observed mean on both populations.
For the mixture, the difference between doubling and quadrupling is
smaller than one Monte Carlo standard error of the difference.\par
\end{samepage}

\begin{table}[!htb]
\centering
\caption{Mean \(W_1\) distance of the empirical CDF for each multiplier \(a\). We distribute \(B\) trials as evenly as possible among \(\lfloor a\sqrt B\rfloor\) subjects. Each entry averages \(1{,}024\) runs.}
\label{tab:counts}
\begin{tabular*}{\linewidth}{@{\extracolsep{\fill}}lccccccc@{}}
\toprule
\(B\) & \(a=1/8\) & \(1/4\) & \(1/2\) & \(1\) & \(2\) & \(4\) & \(8\)\\
\midrule
\multicolumn{8}{c}{Two groups}\\
\(10^2\) & \(0.459\) & \(0.242\) & \(0.189\) & \(0.156\) & \(0.130\) & \(0.109\) & \(0.0883\)\\
\(10^3\) & \(0.233\) & \(0.151\) & \(0.109\) & \(0.0878\) & \(0.0781\) & \(0.0867\) & \(0.0899\)\\
\(10^4\) & \(0.106\) & \(0.0794\) & \(0.0594\) & \(0.0505\) & \(0.0456\) & \(0.0488\) & \(0.0607\)\\
\(10^5\) & \(0.0595\) & \(0.0453\) & \(0.0350\) & \(0.0283\) & \(0.0267\) & \(0.0279\) & \(0.0321\)\\
\(10^6\) & \(0.0330\) & \(0.0253\) & \(0.0201\) & \(0.0163\) & \(0.0155\) & \(0.0164\) & \(0.0191\)\\
\(10^7\) & \(0.0191\) & \(0.0140\) & \(0.0111\) & \(0.00929\) & \(0.00873\) & \(0.00908\) & \(0.0108\)\\
\(10^8\) & \(0.0110\) & \(0.00811\) & \(0.00619\) & \(0.00514\) & \(0.00494\) & \(0.00525\) & \(0.00618\)\\
\(10^9\) & \(0.00585\) & \(0.00461\) & \(0.00357\) & \(0.00298\) & \(0.00282\) & \(0.00298\) & \(0.00348\)\\
\midrule \multicolumn{8}{c}{With \(20\%\) uniform background}\\
\(10^2\) & \(0.453\) & \(0.249\) & \(0.178\) & \(0.148\) & \(0.121\) & \(0.0994\) & \(0.0967\)\\
\(10^3\) & \(0.226\) & \(0.147\) & \(0.106\) & \(0.0798\) & \(0.0710\) & \(0.0748\) & \(0.0753\)\\
\(10^4\) & \(0.107\) & \(0.0772\) & \(0.0570\) & \(0.0466\) & \(0.0428\) & \(0.0425\) & \(0.0504\)\\
\(10^5\) & \(0.0605\) & \(0.0430\) & \(0.0331\) & \(0.0271\) & \(0.0240\) & \(0.0242\) & \(0.0270\)\\
\(10^6\) & \(0.0340\) & \(0.0244\) & \(0.0192\) & \(0.0155\) & \(0.0136\) & \(0.0142\) & \(0.0161\)\\
\(10^7\) & \(0.0187\) & \(0.0136\) & \(0.0108\) & \(0.00841\) & \(0.00797\) & \(0.00803\) & \(0.00916\)\\
\(10^8\) & \(0.0106\) & \(0.00801\) & \(0.00631\) & \(0.00496\) & \(0.00447\) & \(0.00454\) & \(0.00521\)\\
\(10^9\) & \(0.00602\) & \(0.00433\) & \(0.00342\) & \(0.00289\) & \(0.00253\) & \(0.00254\) & \(0.00290\)\\
\bottomrule
\end{tabular*}
\end{table}

\end{document}